\documentclass[a4paper,reqno,11pt]{amsart}

\usepackage[english]{babel}
\usepackage[utf8]{inputenc}
\usepackage[T1]{fontenc}

\usepackage[margin=1.5in]{geometry}

\usepackage[alphabetic]{amsrefs}

\usepackage{amsmath}
\usepackage{amstext}
\usepackage{amsfonts}
\usepackage{amssymb}
\usepackage{amsthm}
\usepackage{amsrefs}
\usepackage{mathtools}
\usepackage{dsfont}
\usepackage{color}
\usepackage{graphicx}
\usepackage[colorinlistoftodos]{todonotes}
\usepackage[colorlinks=true, allcolors=blue]{hyperref}
\usepackage{float}
\usepackage{mathrsfs}
\allowdisplaybreaks

\newtheorem{theorem}{Theorem}[section]
\newtheorem{lemma}[theorem]{Lemma}
\newtheorem{prop}[theorem]{Proposition}

\newtheorem{cor}[theorem]{Corollary}
\newtheorem{thm}[theorem]{Theorem}

\newtheorem{thmintro}{Theorem}

\newtheorem*{cor*}{Corollary}
\newtheorem*{thm*}{Theorem}
\newtheorem*{lem*}{Lemma}

\newtheorem*{prop*}{Proposition}

\theoremstyle{definition}
\newtheorem{definition}[theorem]{Definition}
\newtheorem{defn}[theorem]{Definition}
\newtheorem{example}[theorem]{Example}

\newtheorem*{defn*}{Definition}

\theoremstyle{remark}

\newcommand{\tPi}{\widetilde\Pi}
\newcommand{\norm}[1]{\left\lVert #1\right\rVert}

\newcommand{\act}{\curvearrowright}

\newcommand{\F}{\mathbb F}

\newcommand{\cC}{\mathcal{C}}

\newcommand{\cH}{\mathcal{H}}

\newcommand{\cK}{\mathcal{K}}

\newcommand{\bC}{{\mathbb{C}}}

\newcommand{\bF}{{\mathbb{F}}}

\newcommand{\bZ}{{\mathbb{Z}}}

\newcommand{\fE}{\mathfrak{E}}

\newcommand{\vf}{{\varphi}}

\newcommand{\Aut}{{\rm Aut}}

\DeclareMathOperator{\Ind}{Ind}
\newcommand{\EX}{{\mathfrak E}_X}

\newcommand{\G}{\Gamma}

\usepackage[nodisplayskipstretch]{setspace}

\title[Induced representations of operator spaces I]{Induced representations of operator spaces: The discrete case I}

\author[N. Alam]{Nazmul Alam}
\address{Department of Mathematics\\ University of Houston\\USA}
\email{malam24@CougarNet.UH.EDU}

\author[D. P. Blecher]{David P. Blecher}
\address{Department of Mathematics\\ University of Houston\\USA}
\email{dpbleche@central.uh.edu}

\date{\today}

\begin{document}

\begin{abstract} Given a discrete group $G$  with central subgroup $H$, and an operator space $X$ equipped with a central action of $H$ by complete isometries, we construct an operator space $X_G$ equipped with 
an induced action of $G$ (in the sense of the famous theory of `induced representations').  
This generalizes the finite group case introduced by one of the 
authors and Kalantar, and in particular the complexification of
a real operator space. We show that $X_G$ has the smallest matrix
norms of all standard $G$-ifications of $X$, and for amenable $G$
the largest matrix norms of all $G$-ifications of $X$. Thus in
the latter case $X_G$ is the unique standard $G$-ification of $X$.
When $G$ is amenable we express $X_G$ as an operator module tensor product of $X$ with canonical $C^*$-algebras, 
such as $C^*(G)$ or the acting $C^*$-algebra $D_G$.
In the sequel paper we give conditions under which every
reasonable $G$-ification of $X$ is standard, and investigate many other aspects of the $G$-ification for $G$ discrete.
\end{abstract} 

\thanks{DB was partially supported by NSF Grant DMS-2154903.}

\maketitle

\tableofcontents

\section{Introduction}  A main achievement of the recent paper of one of the authors and Kalantar \cite{BK}  is the induced representation construction in the category of operator spaces (in the completely isometric sense), for finite groups.
 We extend this construction to
discrete groups. (We will give a summary of the sections of the paper and 
our main results later in the Introduction.) Induction can also be performed for Banach spaces,
but there is no canonical choice characterized by isometric uniqueness.
For operator spaces we prove a uniqueness theorem for standard
$G$-ifications. In the sequel paper \cite{GifII} we show that, for a
large class of discrete group actions, the induced space has a
unique reasonable operator space structure. 
As stated in \cite{BK} our induction 
generalizes Ruan's (unique reasonable) complexification of a real operator space  \cite{RComp}.  The latter may be viewed 
as the  induction from $\bZ_2$ to $\bZ_4$ for operator spaces. 

Let $G$ be a discrete group, $H\leq Z(G)$, and $X$ a real or complex
central $H$-modular operator space in the sense of
\cite[Definition~2.14]{BK}. We construct a canonical $G$-modular
operator space $X_G$, the $G$-{\em ification} of $X$, by inducing the
representation of $H$ to $G$ in the sense of Frobenius. 
In a $G$-ification $(V,\Phi)$ of $X$  the translates $\Phi(X) g$, one for each coset of $H$, form a dense algebraic direct
sum in $V$. We call a $G$-ification {\em standard} if there is a completely
contractive projection onto $\Phi(X)$ which annihilates
its translates by elements of $G\setminus H$. 
Write Aut$_H(G)$ for the automorphisms of $G$ which fix $H$ pointwise. 
We call a $G$-ification 
{\em reasonable} if for every $\sigma\in\Aut_H(G)$ the map
\[
\Phi(x)g\longmapsto \Phi(x)\sigma(g),
\qquad x\in X,\ g\in G,
\]
extends to a surjective complete isometry of $V$
(see Definition~\ref{def:reasonable} and the discussion
following Theorem~\ref{absco}).

\begin{thmintro}\label{int:standard}
Let $G$ be a discrete group and $H\le Z(G)$.
Then every real or complex central $H$-modular operator space
$X$ admits a canonical reasonable and standard operator space
$G$-ification $X_G$. Moreover, $X_G$ has the smallest matrix
norms of all standard operator space $G$-ifications of $X$.
If $G$, or equivalently $G/H$, is amenable, then $X_G$ has
the largest matrix norms of all operator space $G$-ifications
of $X$. Thus in this case $X$ admits a unique standard
operator space $G$-ification.
\end{thmintro}

This follows from Proposition~\ref{reasGtion} and
Theorems~\ref{gif:largest} and~\ref{thm:standardunique}.
 Here and below uniqueness is up to a complete isometry preserving
the copy of $X$ and all its $G$-translates.  A space is $H$-ergodic if it has no nonzero $H$-fixed vectors.
We say that $X$ is $H$-ergodically representable if it admits
a completely isometric central $H$-modular representation on an
$H$-ergodic Hilbert space.

In the sequel paper \cite{GifII} we prove the following result.

\begin{thmintro} \label{int}
Assume that $G$ is discrete, $H\le Z(G)$ and that the pair $(G, H)$ is admissible (see Definition {\rm \ref{def:erg+good}}). 
Suppose that $\Aut_H(G)$ is amenable and that $X$ is an
$H$-ergodically representable real or complex central $H$-modular
operator space. Then every reasonable operator space $G$-ification
of $X$, abstract or concrete, is standard. If in addition $G$ is
amenable, then $X$ admits a unique reasonable operator space
$G$-ification. \end{thmintro}

The admissibility condition holds in many interesting examples.   The simple
example in \cite[Example~3.5]{GifII} shows that  admissibility cannot simply be dropped, even
for finite cyclic groups and one-dimensional operator spaces. 

We turn to the structure of our paper, and also mention some main results from the sequel  \cite{GifII}.       
In Section \ref{Gif} we discuss the concrete canonical $G$-ification by means of convolution operators on the induced Hilbert space.
This gives an operator space structure on the $G$-ification.    In Section~\ref{ofo} we
define abstract $G$-ifications and show that every such $G$-ification
has a concrete realization. In Subsection~\ref{mrep} we obtain the matrix
representation. Thus the $G$-ification norm becomes the usual operator space norm on $M_m(X)$ restricted to a subspace of matrices. 
    This is often enormously helpful in computations with the complexification. 
    For example it allows us to  deduce that the canonical matrix norms are
independent of the choice of a central $H$-modular representation of
$X$.

 In Section~\ref{mtp} we begin by studying  $C^*$-algebra $G$-ifications and use
these to establish the largest and smallest matrix norm properties in Theorem \ref{int:standard}. 
As an application, we show that for amenable $G$ the
$G$-ification of a quotient $X/Y$ is the quotient $X_G/Y_G$
of the $G$-ifications (Corollary~\ref{quot}).
As in \cite{BK}, the novel feature here is that we are transferring the concept of operator modules in the sense of  
Christensen-Effros-Sinclair (see e.g.\ \cite[Theorem 3.3.1]{BLM}), and certain of their balanced tensor products,  to a class of abstract operator spaces with a group action. We also transfer to such spaces a couple of other important aspects of the theory of operator modules coming from results about operator space multiplier algebras. 
In Subsection~\ref{gif:tensor}, for amenable $G$, we obtain completely isometric identifications
$$X_G \, \cong \, C^*(G)\, \otimes^{\rm min}_{C^*(H)} \, X \, \cong \,  X \, \otimes^{\rm min}_D \, D_G,$$ where $D$ is the image of $C^*(H)$ in the operator space
centralizer algebra $Z(X)$. 

In Section~\ref{Examples} we give several concrete examples
of $G$-ifications. 

There are also some rather intriguing connections with finite
projective geometry and quantum information theory which,
because of space limitations, we shall not explore here.
For example, for certain groups over finite fields the incidence
geometry of the lines through the origin in $\mathbb F_q^2$
is reflected in the operator space structure of the
$G$-ification. This leads to connections with the topics of mutually unbiased
bases, quantum measurements and quantum state determination.
Indeed the classical reconstruction formulas associated with
mutually unbiased bases have operator space variants, valid
at every matrix level, in which an arbitrary matrix over an
operator space $X$ may be recovered from its diagonals in
$q+1$ suitably chosen orthonormal bases of $\mathbb C^q$,
where $q$ is a prime power. Related examples involve
quaternification of real operator spaces and UHF algebras.

As we shall see in Section~\ref{Gif}, the algebraic induced
representation $\Ind_H^G(X)$ is a dense subspace of $X_G$
for any discrete group $G$. In the sequel paper we show
that for amenable $G$ even the algebraic balanced tensor
product $C^*(G)\otimes_{C^*(H)}X$ embeds faithfully and
densely in
\[
 C^*(G)\otimes^{\rm min}_{C^*(H)}X \cong X_G
\]
(see \cite[Lemma~8.2]{GifII}). The distinction here is that
in the algebraic induced representation the first factor
is the group algebra of $G$, whereas in this algebraic
balanced tensor product it is the entire $C^*$-algebra
$C^*(G)$.

In \cite[Theorem~3.3]{GifII} Theorem~\ref{int} is proved
in the more general setting of a subgroup of $\Aut_H(G)$.
In particular, if $G$ is amenable and
every $g\notin H$ is conjugate to each element of $gH$, then
every $H$-ergodically representable central $H$-modular operator
space $X$ admits a unique operator space $G$-ification, without
any reasonableness assumption.

In the sequel paper we also discuss the extended module action on the $G$-ification. We should note that the primary objective of complexifying a real space $X$ is to obtain a space on which $\bC$ acts canonically. In the general case of $G$-ifications of $H$-modular spaces, the natural choice extending this fact,  the natural algebra  acting on the $G$-ification, is the $C^*$-algebra $D_G$, where $D$ is as defined above. 
We also ask, for a given $H\leq Z(G)$, which $G$-modular operator spaces $Y$ are $G$-ifications of $H$-modular operator spaces $X$. 
This may be viewed as generalizing  the question of which complex operator spaces or $C^*$-algebras arise as  complexifications. 
The results may also be regarded as analogues of the classical Frobenius-Mackey  imprimitivity theorem for induced representations. 

Finally, in the sequel paper we develop a theory of weak*
$G$-ifications of dual operator spaces. Here even for
amenable groups uniqueness of the weak* standard
$G$-ification can fail. Nevertheless we find several
interesting variants in the weak* case. For example, when
$G$ is amenable we describe a largest dual $G$-ification
of a central $H$-modular dual operator space $X$
(see the remarks following \cite[Proposition~7.3]{GifII}).
The canonical weak* $G$-ification is the smallest among
the weak* standard ones, in the sense that it is a
complete quotient of each of them. For finite index pairs
we obtain uniqueness of the weak* $G$-ification within
this class (see \cite[Theorem~4.11 and Corollary~4.12]{GifII}). We also obtain operator space and weak* versions of
Frobenius reciprocity (see \cite[Proposition~7.4]{GifII}). 
For von Neumann algebras we obtain, without any amenability
hypothesis, a largest $W^*$-algebra $G$-ification, given
by a balanced weak* tensor product, and a smallest weak*
standard one, characterized by faithfulness of the
canonical conditional expectation
(see \cite[Theorems~7.1 and~7.2]{GifII}).
We also discuss several more concrete examples of
$G$-ifications.

Because of space and time constraints, we have suppressed development of some interesting directions, such
as the operator space multiplier algebras of the $G$-ification, or explicitly proving that all of our results are 
best possible.  We may do some of this elsewhere.  For example the second author's 2027 PhD  thesis works out some  aspects of our theory in the case of finite-index pairs, where one can often get easier and stronger results. 

For background and preliminary material used in this work, we refer the reader to \cite{BLM,ER,Pisbk} for the operator space aspects, and for real operator spaces 
and their complexification we refer to \cite{RComp,BReal} and references therein.
Of course \cite{BK} is our main source for many of the definitions and perspectives used in our paper, and in particular for 
the $G$-ification in the case that $G$ is finite.   We recall the following definitions and facts from \cite[Definition 2.14]{BK}.

\begin{definition}\label{def:modular}
Let $G$ be any group. By a \emph{left $G$-modular operator space} we mean an operator space $X$ (real or complex), equipped with a left action of $G$ by complete isometries such that there is a completely isometric representation $\rho:X\to B(\cH)$ and a unitary representation $\theta:G\to B(\cH)$ such that $\rho(gx)=\theta(g)\rho(x)$ for all $g\in G$ and $x\in X$. We call a triple $(\theta,\rho,\cH)$ as above a (left) \emph{$G$-modular representation} of $X$. Right $G$-modular operator spaces and representations are defined similarly, and a $G$-modular operator space is simultaneously left and right modular. We say that such an $X$ is a \emph{central $G$-modular operator space} if in addition
$\rho(gx)=\theta(g)\rho(x)=\rho(x)\theta(g) = \rho(xg)$ for all $g\in G$ and $x\in X$.

We say that a left $G$-modular operator space $X$ is \emph{faithful} if the action of $G$ on $X$ is faithful. This implies that the representation $\theta$ is faithful.
\end{definition}

A left $G$-modular representation as above gives an action of $G$ on the Hilbert space $\cH$ defined by $g\cdot\xi:=\theta(g)\xi$, and an action of $G$ on $B(\cH)$ defined by $g\cdot T:=\theta(g)T$ for every $g\in G$, $\xi\in\cH$, and $T\in B(\cH)$.

If $G$ is a group acting on an abstract operator space $X$, we  treat group action constructions analogously to the theory of operator modules (see, e.g., Chapters~3 and~4 in \cite{BLM}, with the real case in \cite{BReal}).
 Here $C^*(G)$ is the full group $C^*$-algebra of the discrete group $G$, over the same base field as $X$. See  \cite{BReal} for the real case. We mention some aspects of this  theory in the setting of $G$-modular spaces. The following is  \cite[Theorem 4.1]{BK}.

\begin{theorem}\label{thm:CES}
\begin{enumerate} 
\item The left and right $G$-actions on a (real or complex) $G$-modular operator space $X$ commute automatically; indeed there exists a completely isometric representation $\Pi:X\to B(\cH)$ and a unitary representation $\pi$ of $G$ on $\cH$ such that
\[
\Pi((hx)k)=\Pi(h(xk))=\pi(h)\Pi(x)\pi(k),\qquad h,k\in G,\ x\in X.
\]
If in addition $X$ is a central $G$-modular operator space, then $\pi(G)$ commutes with $\Pi(X)$, and if also the $G$-action is faithful, then $\pi$ is one-to-one.
\item Viewing left and right $G$-actions as actions of $C^*(G)$, there is a bijective correspondence between $G$-modular operator spaces and nondegenerate $C^*(G)$-operator bimodules in the sense of Christensen--Effros--Sinclair. Similarly for left or right $G$-modular operator spaces.
\end{enumerate}
\end{theorem}

Unlike in \cite{BK}, unless explicitly stated otherwise, the group actions and unitary representations of $H$ in
this paper need not be faithful. We use the same symbol for a unitary representation $\theta$  of $H$  and its associated representation of $C^*(H)$. We write $\theta(C^*(H))$ as $C^*_\theta(H)$.

Representations of a $G$-modular operator space may be chosen to be triples $(\theta,\rho,\cH)$ as above with $\rho(gx)=\theta(g)\rho(x)$ and $\rho(xg)=\rho(x)\theta(g)$ for $g\in G$ and $x\in X$. Henceforth, whenever we write such a triple for a $G$-modular operator space representation we shall assume that these last equations hold.
As mentioned in \cite[Remark 4.2]{BK} one may characterize the left $G$-modular (resp. central $H$-modular) actions on an operator space $X$ in terms of unitaries in the operator space left multiplier $C^*$-algebra $\mathcal A_\ell(X)$ (resp. centralizer algebra $Z(X)=\mathcal A_\ell(X)\cap\mathcal A_r(X)$) and their theory.  See, for example, \cite[Proposition 4.5.8]{BLM}, \cite[Corollary 4.8]{BEZ}, 
and  in the real case \cite[Section 4]{BReal}. Central $H$-modular actions are characterized by the one action being both left and right modular. 

\section{The $G$-ification} \label{Gif} 
We recall the notion of \emph{induced representations} in the sense of Frobenius, in the case of discrete groups.  At the basic algebraic level, the $G$-ification $X_G$ as a vector space coincides with the induced space $\Ind_H^G(X)$ when $[G:H]$ is finite. 

For a  discrete group $G$ with central subgroup $H$ we set $Q = G/H$, with $q : G \to G/H$ the quotient map.  Choose fixed representatives $\{ g_j \} \subset G$ of the classes in $G/H$, with $g_1 = e$.  Let $X$ be a vector space over a field $\bF$ equipped with a linear action of $H$. 
Define $X^{\mathsf{f}}_G$ to be the space of 
functions $\vf: G\to X$ which are finitely supported modulo $H$ (that is $q({\rm supp}(\vf))$ is finite), and satisfy  $\vf(gh) = h^{-1}\vf(g)$ for all $g\in G, h\in H$.
These are functions $\vf : G \to X$ supported on finitely many cosets of $H$ in $G$.
Then $G$ acts on $X^{\mathsf{f}}_G$ by left translations:
\[
(g\cdot \vf) (k) := (\pi_X(g) \vf)(k) = \vf(g^{-1}k) ~~~~~~~ \forall g, k\in G, \vf\in X^{\mathsf{f}}_G .
\]

So, each $g\in G$ defines an invertible linear map $\pi_X(g)$ on $X^{\mathsf{f}}_G$, and the map $\pi_X$ is a representation of $G$ on $X^{\mathsf{f}}_G$. 

If $H\le Z(G)$, then $G$ also acts on $X^{\mathsf{f}}_G$ by right translations $(\vf\cdot g) (k) := \vf(kg^{-1})$, 
$g, k\in G$, $\vf\in X^{\mathsf{f}}_G$.  This  yields a representation  $\pi_X^r$ 
of $G$ on $X^{\mathsf{f}}_G$ commuting with $\pi_X$, namely  $(\pi_X^r(g) \varphi)(k) = \vf(kg)$.    That is $\vf\cdot g = \pi_X^r(g^{-1}) (\varphi)$.

As in  Eq.\ (7) in \cite{BK} given $x\in X$, define $\varphi_x:G\to X$ by
\[
\varphi_x(g):=\begin{cases}g^{-1}x&g\in H,\\0&g\notin H.\end{cases}
\]
Then $\varphi_x\in X^{\mathsf{f}}_G$ for all $x\in X$, and the map
\begin{equation}\label{eq:embedding}
\EX:X\longrightarrow X^{\mathsf{f}}_G,\qquad \EX(x):=\varphi_x
\end{equation}
is an $H$-equivariant $\F$-linear embedding of $X$ into 
 $X^{\mathsf{f}}_G$. When $X$ is understood we sometimes write $\EX$ as $\mathfrak E$.   The group $G$ commutes with 
 ${\mathfrak E}(X)$ in the sense that $g \cdot {\mathfrak E}(x) = {\mathfrak E}(x) \cdot g$ for $g \in G, x \in X$.  
 
Note that if $\pi_X(g)(\varphi_x)=\varphi_x$ for an element $g\in G$ and a nonzero $x\in X$, then $g\in H$ and $gx=x$. In particular, if the $H$-action is faithful then the representation $\pi_X$ of $G$ is faithful, that is, has trivial kernel as a group homomorphism.

If $F \in X^{\mathsf{f}}_G$ and $F(g_j) = x_j$ 
 then we can write $F = \sum_{j} \, g_j \cdot {\mathfrak E}(x_j) =  \sum_{j} \, {\mathfrak E}(x_j) \cdot g_j$. 
 In this way $$X^{\mathsf{f}}_G = \oplus^{\mathsf{f}}_{gH \in Q} \,  {\mathfrak E}(X) \cdot g = \oplus^{\mathsf{f}}_{j} \,  {\mathfrak E}(X) \cdot g_j.$$
 Here the superscript $f$ denotes the (finitely supported) algebraic direct sum.   That this indeed is a direct sum follows
 as in \cite[Lemma 2.13]{BK}: If $\sum_{j} \, g_j \cdot {\mathfrak E}(x_j) = 0$ then evaluating at $g_i$ gives $x_i = 0$.

 For an operator space $X$ and a cardinal $m$, we write $M_m(X)$ for the operator space of matrices with entries in $X$ 
with uniformly bounded finite submatrices (see e.g.\ \cite{BLM,ER}).
 
  \subsection{The concrete canonical operator space $G$-ification} 
  
  Throughout this section $G$ is a discrete group with central subgroup $H$, and $X$ is a  central $H$-modular operator space (complete, as usual). 
 Suppose that $X$ is represented as a central $H$-modular operator space on a Hilbert space $\cH$, via a completely isometric central $H$-modular representation $(\theta,\rho,\cH)$ as in \cite[Section 4.1]{BK}.  So $\theta : H \to U(\cH)$ is a unitary representation, but not necessarily faithful. We will sometimes identify \(X\) with \(\rho(X)\), suppressing \(\rho\) in our notation.  Similarly we will sometimes suppress mention of $\theta$. 
 The well known induced Hilbert space $\cH_G$ (see e.g.\ \cite[Chapter 6]{Folland} and \cite{Mack2})  is 
\[
\cH_G=\left\{\xi:G\to\cH:
\xi(gh)=\theta(h)^{-1}\xi(g), \, 
\sum_{j} \| \xi(g_j) \|^2<\infty\right\},\] with inner product 
\[ \langle\xi,\eta\rangle=\sum_{j}\langle\xi(g_j),\eta(g_j)\rangle .
\]
The inner product is independent of the representatives.    We write $\pi_{\cH} : G \to B(\cH_G)$ for the usual representation
induced from the action $\theta : H \to B(\cH)$. 
The analogue of our map $\fE_{X}$ in (\ref{eq:embedding}) but for $\cH$  is usually
written as $\iota^G_H : \cH \to \cH_G$, or simply as $\iota$ for brevity.   It is an isometry.  Define $V_g=\pi_{\cH}(g) \, \iota^G_H$, which is also an isometry.
(To avoid a conflict of notation with  \cite[Section 5.1]{BK} and our Subsection \ref{mrep} it might have been better to write this $V_g$ as $\iota_g$, although the element 
written $V_j$ in \cite[Section 5.1]{BK}  is related to $\iota_{g_j}$ by a formula that can be used to give another proof of 
Lemma \ref{lem1}.) Note that $V_g^* (\varphi) = \varphi(g)$ for $\varphi \in \cH_G, g \in G$.  Indeed for $\xi \in \cH$ we have from the formula above that 
$$\langle V_g^* (\varphi)  , \xi \rangle = \langle \pi_{\cH}(g^{-1}) \varphi  ,   \iota^G_H (\xi) \rangle = 
\langle (\pi_{\cH}(g^{-1}) \varphi)(e) , \xi  \rangle = \langle \varphi(g) , \xi  \rangle.$$ 
We also have $V_g^* V_k \xi = (V_k \xi)(g) = 0$ if $k$ and $g$ lie in different $H$-cosets.  Thus the $V_{g_j}$ have 
mutually orthogonal ranges.  It follows 
from the fact that $\oplus_j \, V_{g_j} \cH$ is dense in $\cH_G$ that 
$\sum_j \, V_{g_j} V_{g_j}^* = I$ strongly. 

Each $F  \in X^{\mathsf{f}}_G$ acts on $\cH_G$ by convolution: $$(I(F)(\varphi))(g) = \sum_j \, F(g_j) \varphi(g_j^{-1} g) = \sum_{kH \in Q} \, F(k) \varphi(k^{-1} g),$$
noting that the last sums have only finitely many nonzero terms, and  the summands are independent of the choice of representatives. 
As in \cite[Proposition 2.16]{BK} we have that $I$ is well defined and left $G$-equivariant. 
Since only finitely many of the $F(g_j)$ are nonzero,
and left translations on $\cH_G$ are unitary, we have using the norm for $\cH_G$ above that 
\[
\|I(F)\varphi\| \leq
\sum_j \|F(g_j)\|\,\|\varphi\|.
\] 
In particular $I(F)$ is a bounded operator on $\cH_G$. 
 
For $T \in \cC= \theta(H)'$ write $T_G$ for the operator on  $\cH_G$ given by 
$(T_G\varphi)(g)=T\varphi(g)$ for $\varphi\in\cH_G, $ as  in \cite[Lemma 2.15]{BK}.

 \begin{lemma} \label{lem2} Let $(\theta ,\rho,\cH)$ be a completely isometric central $H$-modular representation 
 of $X$.  We have  $I ({\mathfrak E} (x))= \rho(x)_G$ for $x \in X$. 
 Also $I({\mathfrak E}(x)) (\iota \xi)  = \iota(\rho(x) \xi)$ for $x \in X, \xi \in \cH$.    \end{lemma} 
  \begin{proof} Observe that $$(I({\mathfrak E}(x) ) (\varphi))(g) =  {\mathfrak E}(x)(e) \, \varphi(g) = \rho(x) \, \varphi(g) = (\rho(x)_G)(\varphi)(g), \qquad 
  \varphi \in \cH_G.$$ Thus  $I ({\mathfrak E} (x))= \rho(x)_G$. 
Hence  $$(I({\mathfrak E}(x)) (\iota \xi) )(g) = \rho(x) (\iota(\xi)(g)).$$   If $g \in H$ this is $\theta(g)^{-1} \rho(x) \xi = \iota(\rho(x) \xi)(g)$, while if $g \in G \setminus H$
then it is zero, as is $\iota(\rho(x) \xi)(g)$.   \end{proof} 

 \begin{lemma} \label{lem1} $I$ is one-to-one on $X^{\mathsf{f}}_G$.  Also, $V_g^* I(F) V_k = \rho(F(g k^{-1}))$ for $F \in X^{\mathsf{f}}_G$ and $g, k \in G$.  
  \end{lemma} 
  \begin{proof}  For $\xi\in\cH$ we have
\[
 V_g^*I(F)V_k\xi = (I(F)V_k\xi )(g) 
 =\sum_{sH\in Q}\rho(F(s))(V_k\xi)(s^{-1}g)
 =\rho(F(gk^{-1}))\xi .
\]
Indeed, since $V_k\xi$ is supported on $kH$, the only possibly
nonzero summand corresponds to $sH=gk^{-1}H$, and we may choose
$s=gk^{-1}$ as representative. Taking $k = e$ also shows that $I$
is one-to-one.  \end{proof}

\begin{prop}\label{isinv} 
Let $A$ be a real or complex $C^*$-algebra and let $H$ be an abelian group acting (not necessarily faithfully) on the left of $A$ by invertible linear maps.
 The following  are equivalent: 
 \begin{itemize} 
\item [(1)] 
 $A$ is an $H$-centric algebra and the left action of $H$ is left-involutive in the sense of {\rm \cite{BK}}.
\item [(2)]  The action of $H$ on $A$ is  by left multiplication by unitaries  in the center ${\mathcal Z}(M(A))$ of $M(A)$. 
\item [(3)]  $A$ is a central $H$-modular operator space. \end{itemize}
\end{prop} 

\begin{proof}  This follows from the proof of
\cite[Proposition 4.3]{BK}, which works unchanged
without the faithfulness assumption, except that
the homomorphism from $H$ into the unitary group
of $\mathcal Z(M(A))$ need no longer be injective.
\end{proof}

\begin{prop} \label{prop:convolution} Let $A$ be a unital $C^*$-algebra which is a central $H$-modular operator space.
Represent \(A\) faithfully and unitally as a \(C^*\)-algebra on a Hilbert space \(\mathcal H\), writing \(\rho\) for this representation and setting \(\theta(h)=\rho(h\cdot 1_A)\) for \(h\in H\). Then 
$A_G^{\mathsf{f}}$ is a $*$-algebra with operations
\[
(\Phi* \Psi)(g)=\sum_j \Phi(g_j) \, \Psi(g_j^{-1}g),
\qquad
\Psi^*(g)=\Psi(g^{-1})^*, 
\]
and 
$I$ is an injective $*$-homomorphism $A_G^{\mathsf{f}} \to B(\cH_G)$. Moreover,
\begin{itemize}
\item [{\rm (1)}] $I(\pi_A(g)\Psi)=\pi_{\cH}(g) \, I(\Psi)$ and $I(\Psi\cdot g)=I(\Psi) \, \pi_{\cH}(g),$ for $\Psi \in A^{\mathsf{f}}_G$ and $g \in G$.  
\item [{\rm (2)}]  The map $\fE : A \to A^{\mathsf{f}}_G$ is a unital $*$-homomorphism, and its composition with
$I$ is faithful, and hence completely isometric.
\item [{\rm (3)}]  $\sup_j \, \| \Psi(g_j) \|  \leq \| I(\Psi) \| 
\leq \sum_j \, \| \Psi(g_j) \|$. \end{itemize}
\end{prop}

\begin{proof}  Most of this follows as in \cite{BK}.  We have already remarked on the left $G$-equivariance of $I$, that is the first assertion in (1).  
For the second assertion it suffices to take 
$\Psi=k\cdot\mathfrak E(a)$ with $k\in G$ and $a\in A$. Since $\mathfrak E(a)\cdot g=g\cdot\mathfrak E(a)$ and
$I(\mathfrak E(a))$ commutes with $\pi_{\mathcal H}(G)$ by Lemma~\ref{lem2},  
we have $$I(\Psi\cdot g)
 =\pi_{\mathcal H}(kg)I(\mathfrak E(a))=\pi_{\mathcal H}(k)I(\mathfrak E(a))\pi_{\mathcal H}(g)
 =I(\Psi)\pi_{\mathcal H}(g).$$
 
 (2)\ As in \cite[Lemma 2.17]{BK}, $\fE : A \to A^{\mathsf{f}}_G$ is a unital $*$-homomorphism, as is its composition with $I$.
 Moreover this composition is faithful, as is clear from the first equation in Lemma \ref{lem2}. 

(3)\ The upper estimate was established above Lemma~ \ref{lem2}.
For the lower estimate, Lemma~ \ref{lem1} gives
$\|\Psi(g_j)\|=\|V_{g_j}^* I(\Psi)\iota\|\leq\|I(\Psi)\|.$
\end{proof}

We write $X_G$ for the completion of $X_G^{\mathsf{f}}$ in the operator space
matrix norms induced by $I$. The concrete canonical $G$-ification of
$X$ on $\mathcal H_G$ is
\begin{equation}\label{eq:gif-completion}
 I(X_G)=\overline{I(X_G^{\mathsf{f}})}^{\|\cdot\|}
 \ \subseteq\ \overline{I(\mathcal C_G^{\mathsf{f}})}^{\|\cdot\|}
 \ \subseteq\ B(\mathcal H_G),
\end{equation}
where $\mathcal C=\theta(H)'\subseteq B(\mathcal H)$. 
Indeed, $\rho(X)\subseteq\mathcal C$, and since $H$ is abelian we have
$\theta(H)\subseteq Z(\mathcal C)$. Thus $\mathcal C$ is a central
$H$-modular $C^*$-algebra under the action $h\cdot a=\theta(h)a$.
Identifying $X$ with $\rho(X)$, we obtain the canonical $G$-ification
of $X$ as the closed subspace of the canonical $G$-ification of
$\mathcal C$ generated by the $G$-translates of the copy of $X$.
Both convolution representations act on the same induced Hilbert
space $\mathcal H_G$.
 We will see later that this 
$G$-ification is independent of the chosen central modular representation of $X$.

Equivalently, using Lemma \ref{lem2} and Proposition \ref{prop:convolution}, the concrete canonical $G$-ification of $X$ on $\cH_G$ 
is the norm closure of $$\oplus^{\mathsf{f}}_j \, \{ \rho(x)_G  : x \in X \} \, \pi_{\cH}(g_j) = \oplus^{\mathsf{f}}_j \, I({\mathfrak E}(X) ) \, \pi_{\cH}(g_j)$$
in $B(\cH_G)$.

By Lemma~\ref{lem1}, $\sup_{g\in G}\|\Psi(g)\|\leq\|I(\Psi)\|$
for $\Psi\in X_G^{\mathsf{f}}$. Thus if $I(\Psi_n)\to T$ in norm, the
$\Psi_n$ converge uniformly to an $X$-valued function which we shall write as $\Psi_T$,
independent of the approximating sequence, since $X$ is complete.
This allows us to regard an element $T$  in the concrete canonical $G$-ification as a function $\Psi_T$ 
on $G$.
The estimate
\[
\sup_{g\in G} \, \| \Psi_n(g)-\Psi_T(g) \| = \sup_{g\in G} \, \| V_g^* (I(\Psi_n)-T) V_e \|
\leq \| I(\Psi_n)-T \|  \to 0 
\]
implies that $\Psi_T(gh) = h^{-1} \, \Psi_T(g)$. We deduce that 
\begin{equation}\label{eq:compression}
V_g^*TV_k=\lim_n \rho(\Psi_n(gk^{-1}))=\rho(\Psi_T(gk^{-1})),
\qquad g,k\in G.
\end{equation}
Since the (mutually orthogonal) ranges of the $V_{g_j}$ span a dense subspace
of $\cH_G$, the 
 matrix  $[\Psi_T(g_i g_j^{-1})]_{i,j} \in M_m(X),$ 
where $m=|Q|$, determines $T$. 
We may now write $T=I(\Psi_T)$.  Indeed for $\varphi\in\cH_G$, applying $V_g^*T$ to the orthogonal expansion  $\varphi = \sum_j \, V_{g_j} V_{g_j}^* \varphi$ gives the convolution formula on the completion
$$(T\varphi)(g)
=\sum_{j} \, V_g^* T V_{g_j} V_{g_j}^* \varphi = \sum_{j} \, 
\rho(\Psi_T(gg_j^{-1}))\varphi(g_j) =\sum_{kH\in Q}\rho(\Psi_T(k))\varphi(k^{-1}g).$$
The last sum here  is a  reindexing by $kH=gg_j^{-1}H$.

Similarly for $A$ as in Proposition \ref{prop:convolution},  the concrete canonical $G$-ification $I(A_G)$ of  $A$ on $\cH_G$ is a $C^*$-algebra whose 
product  and involution are given by the expected formulas
\[
\Psi_{ST}(g)=(\Psi_S*\Psi_T)(g)
=\sum_j\Psi_S(g_j)\,\Psi_T(g_j^{-1}g),
\qquad
\Psi_{T^*}(g)=\Psi_T(g^{-1})^*.
\]
Indeed, for \(\xi\in\mathcal H\) and identifying $A$ with $\rho(A)$, we have
\[
\begin{aligned}
\Psi_{ST}(g)\xi
&=V_g^*ST\iota\xi\\
&=\sum_j V_g^*SV_{g_j}V_{g_j}^*T\iota\xi\\
&=\sum_j\Psi_S(gg_j^{-1})\Psi_T(g_j)\xi\\
&=\sum_j\Psi_S(g_j)\Psi_T(g_j^{-1}g)\xi,
\end{aligned}
\]
where the last equality follows by reindexing, since the \(gg_j^{-1}\) also form a complete set of coset representatives of \(H\) in \(G\), and the convolution summands are independent of the choice of representatives.
The sums here converge in norm.  Indeed setting $P_J=\sum_{j\in J}V_{g_j}V_{g_j}^*$ 
for finite subsets \(J\) of the index set, we have
$\|(I-P_J) \, T \, \iota\|\longrightarrow 0.$   Indeed this is obvious if $T \in I(A^{\mathsf{f}}_G)$, and so holds by a standard
triangle inequality argument for $T \in I(A_G)$. The involution formula follows by taking adjoints as in \cite{BK}.

By Proposition~ \ref{prop:convolution} (1), applied to $\mathcal C=\theta(H)'$, and density,
the actions of $G$ on $X_G^{\mathsf{f}}$ extend to $I(X_G)$ by
\[
 g\cdot T=\pi_{\mathcal H}(g)T,\qquad T\cdot g=T\pi_{\mathcal H}(g).
\]
Continuity of evaluation gives
\[
 \Psi_{g\cdot T}(k)=\Psi_T(g^{-1}k),\qquad
 \Psi_{T\cdot g}(k)=\Psi_T(kg^{-1}).
\]
In particular the two actions agree on $I(\mathfrak E(X))$.
Taking $X=A$ extends Proposition~ \ref{prop:convolution} (1) to $A_G$.

\subsection{Concrete operator space $G$-ifications} 

Again, throughout this section $G$ is a discrete group with central subgroup $H$, and $X$ is a  central $H$-modular operator space (complete, as usual).

\begin{definition}\label{def:concrete}
 A \emph{concrete operator space $G$-ification} of $X$ is a quadruple $(V,\pi,\Pi,\cK)$, where $\pi$ is a unitary representation of $G$ on $\cK$, $V$ is a closed subspace of $B(\cK)$, and $\Pi:X\to V$ is a complete isometry satisfying the following conditions.
\begin{enumerate}
\item $\Pi(X)\subseteq\pi(G)'$.
\item $\Pi(hx)=\pi(h)\Pi(x)$ for $h\in H,\ x\in X$.
\item The correspondence
\[
g \cdot \fE_X(x)\longmapsto \pi(g) \Pi(x)
\]
induces a linear isomorphism $\tPi$ of $X_G^{\mathsf{f}}$ onto a dense linear subspace of $V$.
\end{enumerate}
We say that this $G$-ification is {\em standard} if there is a completely contractive 
projection  $\tPi(X_G^{\mathsf{f}}) \to \Pi(X)$  which 
annihilates $\pi(G \setminus H) \cdot \Pi(X)$. 
\end{definition}

Denote by $\Aut_H(G)=\{\sigma\in\Aut(G) : \sigma(h) = h \text{ for all } h\in H\}$  the group of all automorphisms of $G$ that restrict to the identity on $H$.
For every $\vf\in X^{\mathsf{f}}_G$ and $\sigma\in \Aut_H(G)$, we have $\vf\circ \sigma\in X^{\mathsf{f}}_G$ (viewing $\vf$ as a function on $G$).
In particular, we have a (left) action $\Aut_H(G)\act X^{\mathsf{f}}_G$ given by $\sigma\cdot \vf := \vf\circ \sigma^{-1}$. 
As in \cite{BK} this action plays a crucial role in determining the operator space structure of the $G$-ification.

\bigskip 

For $\sigma \in {\rm Aut}_H(G)$ we write $u_\sigma$ for the unitary automorphism of $\cH_G$ induced by $\sigma$, given by $u_\sigma\xi=\xi\circ\sigma^{-1}$.  Then $u_\sigma V_g = V_{\sigma(g)}$ for $g \in G$.

\begin{definition}\label{def:reasonable}
For $\G\leq\Aut_H(G)$ a concrete $G$-ification is \emph{$\G$-reasonable} if, for every $\sigma\in\G$, $n\geq1$ and $P\in M_n(X_G^{\mathsf{f}})$,
\[
\norm{\tPi^{(n)}(\sigma\cdot P)}
=\norm{\tPi^{(n)}(P)} .
\]
We say \emph{reasonable} when $\G=\Aut_H(G)$.
\end{definition}

Equivalently, every finite sum $\sum_i\Pi(x_i)\pi(g_i)$ has the same norm after replacing $g_i$ by $\sigma(g_i)$, and similarly  with matrix coefficients. Since $\sigma^{-1}\in\G$, these maps extend to surjective complete isometries of $V$.

\begin{prop} \label{reasGtion} Let $X$ be a central $H$-modular operator space. Then the concrete canonical $G$-ification $$(I(X_G),\pi_{\cH}, I \circ \fE_X , \cH_G)$$ is a reasonable and standard 
concrete operator space $G$-ification of $X$. \end{prop}

\begin{proof} We saw above Definition \ref{def:concrete} that $I(\fE(X))$ commutes with $\pi_{\cH}(G)$.
Item (2) in Definition \ref{def:concrete} is obvious, as is (3), taking $\tPi = I$ on $X^{\mathsf{f}}_G$. 
For $\sigma\in\operatorname{Aut}_H(G)$ we have, as in
\cite[Lemma~2.18]{BK},
\[
 I(\varphi\circ\sigma^{-1})=u_\sigma I(\varphi)u_\sigma^*,
 \qquad \varphi\in X_G^{\mathsf{f}} .
\]
Thus the action extends to $I(X_G)$ by complete isometries,
giving reasonableness. 
 Finally, that this $G$-ification is standard follows from equation (\ref{eq:compression}) and Lemma \ref{lem2} because the canonical expectation takes $T$ to the image of  $\Psi_T(e)$, and indeed $\rho(\Psi_T(e)) = \iota^* T \iota$.  
 \end{proof}

\begin{defn}\label{def:erg+good}
We say the action of $H$ on $X$ is \emph{ergodic} (or that $X$ is $H$-ergodic) if 0 is the unique $H$-fixed vector in $X$.
That is, $X^H = (0)$ where $X^H$ denotes the $H$-fixed vectors in $X$. We say that a central $H$-modular operator space $X$ is
\emph{$H$-ergodically representable} if it admits a completely
isometric central $H$-modular representation $(\theta,\rho,\mathcal H)$
for which $\mathcal H^H=(0)$. In this case $X$ is $H$-ergodic.
Indeed, if $x\in X^H$, then the range of $\rho(x)$ is contained in
$\mathcal H^H$, so that $\rho(x)=0$ and hence $x=0$. 

We say the pair $(G, H)$ is \emph{admissible} if there is a subgroup $\G$ of $\Aut_H(G)$ such that $H\subseteq \{g^{-1}\sigma(g) : \sigma\in \G\}$ for every $g\in G\setminus H$.
In this case, we say that the pair $(G, H)$ is $\G$-{admissible}.
\end{defn}

Note that if the pair $(G, H)$ is $\G$-admissible for some $\G\le \Aut_H(G)$, then it is also $\Aut_H(G)$-admissible.  In the sequel paper \cite{GifII} we will often consider the case that Inn$(G) \subseteq \Gamma$, and in particular that Inn$(G) = \G$.

If $X$ is $H$-ergodic, then so is its canonical $G$-ification $X_G$.
Indeed, if $\Psi\in X_G$ is fixed by $H$, then for $h\in H$ and
$g\in G$, centrality of $H$ and covariance give
\[
\Psi(g)=(h\cdot\Psi)(g)=\Psi(h^{-1}g)
       =\Psi(gh^{-1})=h\Psi(g).
\]
Thus $\Psi(g)\in X^H=(0)$ for every $g\in G$, and hence $\Psi=0$.

Similarly $(\cH_G)^H=(\cH^H)_G\cong\ell^2(G/H,\cH^H)$, since the
$H$-fixed functions are precisely those constant on $H$-cosets with
values in $\cH^H$.

\begin{prop} \label{ifgFP} 
Assume that the action of $H$ on $X$ is ergodic and the pair $(G, H)$ is $\G$-admissible for some $\G\le \Aut_H(G)$. Then
\[
\fE_X(X) = (X_G)^{\G} .
\] \end{prop}

\begin{proof}
Let $x\in X$, $\sigma \in \G$, and let $g\in G$. If $g\in H$, then $(\vf_x\circ\sigma) (g) = \vf_x(g)$ since $\sigma$ restricts to the identity on $H$, and if $g\notin H$ then $\sigma(g)\notin H$ and hence $\vf_x(\sigma (g)) = 0 = \vf_x(g)$ by the definition of $\vf_x$. This shows $\fE_X(X) \subseteq (X_G)^{\G}$.

Conversely, if  $\vf\in (X_G)^{\G}$, and $x_0 = \vf(e)$ then for every $h\in H$ we have
\[
\vf(h) = \vf(eh) = h^{-1}\vf(e) = 
\vf_{x_0}(h) .
\]
On the other hand, if $g\in G\setminus H$, then since the pair $(G, H)$ is $\G$-admissible, for each $h \in H$ there exists $\sigma\in \G$ such that $\sigma(g) = gh$. Then,
\[
h^{-1} \vf(g) = \vf(gh) = \vf(\sigma(g)) = \vf(g) .
\]
This shows that $\vf(g)$ is an $H$-fixed element of $X$, hence $\vf(g)= 0$ by the ergodicity assumption. Thus, $\vf = \vf_{x_0}$.
\end{proof}

\section{Other forms of the canonical $G$-ification} \label{ofo} 

Throughout this section $G$ is a discrete group with central subgroup $H$, and $X$ is a  central $H$-modular operator space (complete, as usual). 
By an $H$-intertwiner we mean a linear map $T:X\to Y$ between
spaces with $H$-actions such that $T(hx)=hT(x)$ for every
$h\in H$ and $x\in X$.

\subsection{Abstract $G$-ifications} \label{ag}
\begin{defn} \label{def:abs-Gif}
By an {\em abstract operator space $G$-ification of $X$} we mean a  pair $(V, \Phi)$ 
where $V$ is a complete $G$-modular  operator space  with 
 $hv = vh$ for $v \in V, h \in H$,  
and $\Phi : X \to V$ is a complete isometry and $H$-intertwiner into $\{ v \in V : g v = v g \; \textrm{for all} \, g \in G \}$.  We also assume that the sum of the spaces $g \, \Phi(X)$ for $gH \,\in\, G/H$ is an algebraic direct sum 
$\bigoplus\nolimits_{gH \,\in\, G/H}^{\mathsf{f}}  \, g \, \Phi(X)$ which is dense in $V$. 
We say that this $G$-ification is {\em standard} if there is a completely contractive 
projection  $\bigoplus\nolimits_{gH \,\in\, G/H}^{\mathsf{f}}  \, g \, \Phi(X)  \to \Phi(X)$  which 
annihilates $(G \setminus H) \cdot \Phi(X)$. 
\end{defn} 

We record a useful observation. Suppose that $V$ is a complete
$G$-modular operator space with $hv=vh$ for $h\in H$, $v\in V$,
and that $j:X\to V$ is a completely contractive $H$-intertwiner
whose range commutes with $G$ and whose translates span a dense
subspace of $V$. If there is a complete contraction $L:V\to X$ with
\[
 Lj=I_X,\qquad L(gj(x))=0\quad(g\notin H,\ x\in X),
\]
then $j$ is a complete isometry. Applying $L(g_i^{-1}\,\cdot\,)$
to a finite relation $\sum_k \, g_kj(x_k)=0$ gives $x_i=0$ for each
$i$. Thus $(V,j)$ is a standard $G$-ification, with projection $jL$. 

We identify two operator space $G$-ifications  $(V, \Phi)$ and $(W, \Psi)$ of $X$ if there exists a surjective complete isometry 
$j : V \to W$ such that 
$j (\Phi(x) \, g) = \Psi(x) g$ for $x \in X$ and $g \in G$. 
Notice that this implies that $j \circ \Phi = \Psi, j(v g) = j(v) g$ and $j(g v) = g j(v)$ for $v \in V$ and $g \in G$. 

Every concrete operator space $G$-ification $(V, \pi, \Pi, \cK)$ of $X$ may be viewed as an abstract operator space $G$-ification of $X$.  Indeed $V$ is an operator $C^*(G)$-bimodule, and hence
a $G$-modular operator space, since
$\pi(G)V+V\pi(G)\subseteq V$.  Since $\pi(H)$ commutes with $\pi(G)$ and $\Pi(X)$, it is easy to see that $hv = vh$ for $v \in V, h \in H$. 
The other conditions of being an  abstract operator space $G$-ification are obvious. The next result shows that every abstract operator space $G$-ification of $X$
may be identified in the sense above with  an appropriate concrete operator space $G$-ification.   Thus for the most part we may treat concrete and abstract operator space $G$-ifications interchangeably.

\begin{thm} \label{absco} 
Let $G$ and $H$ be as above, with $H\le Z(G)$,  and let $(V, \Phi)$ be an abstract operator space $G$-ification of $X$.
Then there exist a unitary representation $\pi$ of $G$
on a Hilbert space $\cK$ and a completely isometric
representation $\Psi: V \to B(\cK)$ such that
$(\Psi(V), \pi, \Psi \circ \Phi, \cK)$ is a concrete
operator space $G$-ification of $X$, and 
$(\Psi(V), \Psi \circ \Phi)$ is identifiable with
$(V,\Phi)$ in the sense above. If $V$ is a standard $G$-ification
then so is $W = \Psi(V)$.
\end{thm}

\begin{proof}    As  in the proof of \cite[Theorem 4.6]{BK} apply Theorem  \ref{thm:CES} (1) to $V$ to obtain $\Psi$ and $\pi$.  Set $\Pi = \Psi \circ \Phi$.  
The proof of the corresponding result in \cite{BK} works unchanged up until the 
 word `Finally'. 
 In our case we then have that $$\sideset{}{^{\mathsf{f}}}\bigoplus_{gH\,\in\, G/H} \, \Psi(\Phi(X) g) = \sideset{}{^{\mathsf{f}}}\bigoplus_{gH\,\in\, G/H} \, \Pi(X) \pi(g) .$$  This sum is direct and is dense in $\Psi(V)$ since $\Psi$ is a complete isometry.  
 Thus $(\Psi(V) , \pi ,  \Psi \circ \Phi, \cK)$ 
is a concrete operator space $G$-ification of $X$.  Similarly, since $\Psi$ is a complete isometry, 
if $V$ is standard, 
then so is $W$. 
\end{proof}

In the above setup, the map from the dense subspace
$\bigoplus\nolimits_{gH \in G/H}^{\mathsf{f}} \Phi(X)g$ of $V$ to $X^{\mathsf{f}}_G$
defined by
\[
\sum_j \Phi(x_j)g_j \mapsto
\sum_j \fE_X(x_j)\cdot g_j
\]
is a linear (algebraic) isomorphism. 
Under this identification the canonical action of
$\Aut_H(G)$ is given by
\[
\alpha_\sigma(\Phi(x)g)=\Phi(x)\sigma(g),
\qquad x\in X,\ g\in G.
\]
As in Definition~\ref{def:reasonable}, we say that
$(V,\Phi)$ is $\G$-reasonable if these maps are
completely isometric for $\sigma\in\G$, in which case
they extend to surjective complete isometries of $V$.
We say  that it is reasonable if $\G=\Aut_H(G)$.

\begin{defn} \label{def:cabs-Gif}
 An abstract $G$-ification $(V,\Phi)$ of a unital $C^*$-algebra
$A$ (which is also a  central $H$-modular operator space) will be called a {\em $C^*$-algebra $G$-ification of $A$} 
if $V$ is a unital $C^*$-algebra, $\Phi$ is a unital
$*$-homomorphism, and the left and right actions of $G$ on $V$
are given by left and right multiplication, respectively,
by the unitaries of a unitary representation of $G$ in $V$.  \end{defn}

 For $A$ as in Definition~\ref{def:cabs-Gif}, the space $A_G$ defined by
\eqref{eq:gif-completion} using a faithful unital $H$-modular
$*$-representation of $A$ is a $C^*$-algebra $G$-ification of $A$.
 Indeed $A_G$ may be viewed as the 
 $C^*$-algebra $I(A_G) \subseteq B(\cH_G)$, with  left and right actions of $G$ given by left and right multiplication by the  unitary representation  $\pi_{\cH}(\cdot) I(\fE (1))$ of $G$ in $I(A_G)$.

\subsection{The matrix representation of the canonical $G$-ification} \label{mrep}

Again, let $G$ be a discrete group, let $H\leq Z(G)$, and let $X$ be a real
or complex central $H$-modular operator space. Set $m=|G/H|$. We show
directly from the convolution construction that the canonical
$G$-ification $X_G$ may be realized completely isometrically as a
closed subspace of $M_m(X)$. Since $g_1=e$, the first column of the
matrix gives the values of the corresponding function at the chosen
representatives $g_i$ of the cosets of $H$ in $G$.

Fix a central $H$-modular representation $(\theta,\rho,\cH)$ of $X$. Thus $\theta$ is a unitary representation of $H$ and $\rho:X\to B(\cH)$ is a complete isometry. 
As in \cite[Section~5.1]{BK}, define index $r_{ij}$ and $h_{ij}\in H$ by
\[
  g_i g_j^{-1}=g_{r_{ij}}h_{ij},
  \qquad\text{and set}\qquad
  V_k=[\delta_{k,r_{ij}}\theta(h_{ij})^{-1}]_{i,j}.
\]
Note that $m$ need not be finite nor countable.
Identifying $X$ and $\rho(X)$, we define $G(X)$ to be the norm closure   in $M_m(X)$ of the span of the $V_k (I_m \otimes \rho(X))$. 
That is, of the span of the $[\delta_{k,r_{ij}} h_{ij}^{-1} x ]$ for $x \in X$.   Define  $W : \cH_G \to \cH^{(m)}$ to be the  unitary  $W(\varphi) = [\varphi(g_j)]$, as in \cite{BK}. 

We have, essentially as in \cite[Lemma 5.1]{BK}, that:

\begin{lemma}
\label{mfg}
For a central $H$-modular representation $(\theta,\rho,\cH)$
of $X$, the map $W : \cH_G \to \cH^{(m)}$ above is a unitary
with
\[
W \pi_{\cH}(g_j) W^* = V_j, \qquad
W \pi_{\cH}(h) W^* = I_m \otimes \theta(h), \qquad
W I(\fE(x)) W^* = I_m \otimes \rho(x),
\]
for all $j$, and for all $h \in H$ and $x \in X$.  In particular, each $V_j$
is unitary.
Also, the sum of the subspaces $V_j (I_m \otimes \rho(X))$
is direct. Moreover, $T \mapsto W T W^*$ is a complete
isometry from $I(X_G)$ onto $G(X)$ taking the element
$I(\fE(x) \cdot g_j)$ to
\[
(I_m \otimes \rho(x)) V_j = V_j (I_m \otimes \rho(x)).
\]
Indeed, $G(X)$ is a $G$-modular operator space and a standard
abstract operator space $G$-ification of $X$, and may be
identified with the canonical $G$-ification $I(X_G)$
as an abstract $G$-ification of $X$. Moreover, 
 $$W T W^* = [\rho(\Psi_T(g_i g_j^{-1}))]_{i,j} \; , \qquad T \in I(X_G).$$  That is, the matrix in $M_m(X)$ corresponding to $\Psi \in X_G$ is
$[\Psi(g_i g_j^{-1})]$. 
\end{lemma}

\begin{proof}
The identities $W \pi_{\cH}(g_j) W^* = V_j$ and
$I_m \otimes \theta(h) = W \pi_{\cH}(h) W^*$ follow as
in \cite[Section 5.1]{BK}.
(The proofs there do not use faithfulness of $\theta$.)
For $\varphi \in \cH_G$ we have by Lemma \ref{lem2} that 
$$W I(\fE(x)) \varphi
= W \rho(x)_G (\varphi) \
= [(\rho(x)_G (\varphi))(g_j)]_j 
= [\rho(x) \varphi(g_j)]_j 
= (I_m \otimes \rho(x)) W \varphi.$$
So $W I(\fE(x)) W^* = I_m \otimes \rho(x)$. Hence by Proposition~\ref{prop:convolution}(1) we have 
$$
W I(\fE(x) \cdot g_j) W^*
= W I(\fE(x)) W^* W \pi_{\cH}(g_j) W^* = (I_m \otimes \rho(x)) V_j.$$
It follows by density that $T \mapsto W T W^*$ is a complete
isometry from $I(X_G)$ onto $G(X)$ taking the element
$I(\fE(x) \cdot g_j)$ to $(I_m \otimes \rho(x)) V_j$.
That
\[
(I_m \otimes \rho(x)) V_j = V_j (I_m \otimes \rho(x))
\]
is clear from the permutation matrix form of the $V_j$
and the fact that $\rho(X) \subseteq \theta(H)'$.

Thus $G(X)$ is a $G$-modular operator space with the left
(resp.\ right) action of $g = g_j h$ given by left
(resp.\ right) multiplication by $(I_m \otimes \theta(h)) V_j$.
The above complete isometry identifies the two spaces as
abstract $G$-ifications of $X$, so the indicated sum is direct and  $G(X)$ is standard
since $I(X_G)$ is standard  by Proposition~\ref{reasGtion}.

To see that
\[
W T W^* = [\rho(\Psi_T(g_i g_j^{-1}))],
\]
it suffices to check that the $(i,j)$-entries of the two sides
agree.  Let $J_j : \cH \to \cH^{(m)}$ denote the canonical
isometric embedding into the $j$th summand.  By the definition
of $W$, for $\varphi \in \cH_G$ we have
$J_j^* W \varphi
= \varphi(g_j) = 
V_{g_j}^* \varphi.$
Hence the $(i,j)$-entry of
$W T W^*$ is
\[
J_i^* W T W^* J_j
= V_{g_i}^* T V_{g_j}
= \rho(\Psi_T(g_i g_j^{-1})),
\]
where the last equality is \eqref{eq:compression}.
\end{proof}

If $(x_k)$ is a finitely supported tuple with entries in $X$,
then just as in \cite[Section 5.1]{BK} we have 
\[
[h_{ij}^{-1} x_{r_{ij}}]
= \sum_k \, (I_m \otimes x_k) V_k
= \sum_k \, V_k (I_m \otimes x_k).
\] As usual, this notation implicitly identifies \(X\) with \(\rho(X)\).  Such matrices $[h_{ij}^{-1} x_{r_{ij}}]$ 
are dense in $G(X)$. 

It follows that the canonical operator space structure on $X_G$ is
independent of the choice of the completely isometric central
$H$-modular representation of $X$. Indeed, by Lemma~\ref{mfg} the matrix
associated with $\Psi\in X_G^{\mathsf{f}}$ is $[\Psi(g_i g_j^{-1})]_{i,j}\in M_m(X).$
For $[\Psi_{ab}]\in M_n(X_G^{\mathsf{f}})$ its norm is therefore the norm of
\[
             \big[\, [\Psi_{ab}(g_i g_j^{-1})]_{a,b=1}^n\,\big]_{i,j}
                    \quad\hbox{in } M_m(M_n(X)).
\]
This norm is the supremum of the norms of its finite submatrices.

\begin{cor} \label{csmc} Let $A$ be a unital $C^*$-algebra which is also a central
$H$-modular operator space, represented as in
Proposition {\rm \ref{prop:convolution}}. Then  $G(A)$ is a $C^*$-algebra, 
and is a $C^*$-algebra  $G$-ification of $A$, and may be
identified with the canonical $C^*$-algebra   $G$-ification $A_G$
discussed in the paragraph following  Definition {\rm \ref{def:cabs-Gif}}. 
\end{cor} 

\begin{proof}  
Identify $A_G$ with $I(A_G)$ using the given faithful unital
$*$-representation $\rho$ of $A$ and $\theta(h)=\rho(h\cdot 1_A)$.
By Lemma~\ref{mfg}, conjugation by $W$
maps $I(A_G)$ onto $G(A)$, takes $I(\fE_A(a))$ to $I_m\otimes\rho(a)$
and intertwines the left and right $G$-actions. Thus it gives the
required $*$-isomorphism of $G$-ifications.
Compare \cite[Theorem~5.2]{BK} for the finite group case. 
\end{proof}

We will often view the $G$-ification $X_G$ as the subspace
$G(X) \subset M_m(X)$ above where $m = |G/H |$.  

For example:  \begin{cor}\label{thm:Gif-map-isom} Assume $H\le Z(G)$ as usual.  Let $X$ and $Y$ be central $H$-modular  operator spaces. An $H$-intertwiner  $T:X\to Y$ is completely isometric (resp.\ completely contractive) if and only if 
  $T_G$ is completely isometric (resp.\ completely contractive). \end{cor} \begin{proof} Clearly $T_G$ may be identified with $T \otimes I_m$ restricted to $G(X)$.  \end{proof}

(More formally, $T:X\to Y$ is completely
isometric (resp.\ completely contractive) if and only if $T_G$ on $X^{\mathsf{f}}_G$ 
extends to a complete isometry (resp.\ complete contraction)
from $X_G$ to $Y_G$.)

\section{Induced representations, $C^*$-algebra $G$-ifications and module tensor products} \label{mtp} If $E$ is a vector space which is the space of a
representation of $H$, then the induced representation
may be viewed as the module tensor product
\[
W = \bF(G) \otimes_{\bF(H)} E,
\]
where $\bF(G)$ is the group algebra of $G$
(see e.g.\ \cite[Chapter III, Section 5]{Brown}, \cite[p.~499]{Hig}, \cite[p.~177]{Rief},
and \cite[Lemma 1.2]{Xi}). 
Indeed there is a canonical representation $\pi$ of $G$
on $W$ given by left multiplication on the first factor,
and
\[
W = \bigoplus_{gH \in G/H} \pi(g)\Pi(E),
\]
where $\Pi(x) = e \otimes x$ for $x \in E$. That these spaces span $W$ follows from the fact that
$g_jh\otimes x=g_j\otimes hx$ for $h\in H$ and $x\in E$. 
Let $P_H:\mathbb F(G)\to\mathbb F(H)$ be restriction to $H$.
Since $P_H$ is a right $\mathbb F(H)$-module map (see e.g.\ \cite[proof of Theorem~3.5]{Bal}), the maps
\[
 Q_i:W\longrightarrow E,\qquad Q_i(a\otimes x)=P_H(g_i^{-1}a)x
\]
are well defined. We have $Q_i(g_j\otimes x)=\delta_{ij}x$.
In particular $Q_1\Pi=I_E$, since $g_1=e$, so $\Pi$ is one-to-one.
Applying $Q_i$ to a finite relation $\sum_j g_j\otimes x_j=0$
gives $x_i=0$ for each $i$, proving directness of the sum.
Thus $W\cong\operatorname{Ind}_H^G(E)$ as $G$-representations.

For unital $C^*$-algebras $A, B$ and $C$, with specified unital
$*$-homomorphisms from $B$ into the centers of $A$ and $C$, we write
$C \otimes^{\rm max}_B A$ for the quotient of the maximal
$C^*$-algebra tensor product $C \otimes^{\rm max} A$ by the
closed ideal which is the closed linear span of terms
\[
xb \otimes y - x \otimes by,
\qquad x \in C,\ b \in B,\ y \in A.
\]
That this closed span is a two-sided ideal follows immediately
from the centrality assumption.

\begin{thm} \label{unifCGif} 
Let $G$ be a discrete group, and let $H \leq Z(G)$.
Suppose that $A$ is a unital $C^*$-algebra which is also a
central $H$-modular operator space.
Then the largest (or universal) abstract $C^*$-algebra
$G$-ification of $A$ is
\[
V = C^*(G) \otimes^{\rm max}_{C^*(H)} A,
\]
with $\Pi(a) = 1 \otimes a$ for $a \in A$.
This $G$-ification is standard and reasonable.

More precisely, if $(W,\Phi)$ is any other unital abstract
$C^*$-algebra $G$-ification of $A$, then there is a unique
surjective $*$-homomorphism $q : V \to W$ satisfying
\[
q(g \, \Pi(a)) = g \, \Phi(a),
\qquad g \in G,\ a \in A.
\]
\end{thm}

\begin{proof}
The action of $H$ on $A$ is given
by a unital $*$-homomorphism
$\alpha : C^*(H) \to Z(A)$, by Proposition \ref{isinv}.
There is a canonical unitary representation $\pi$ of $G$ in $V$
given by $\pi(g) = u_g \otimes 1_A$, where $u_g$ denotes the
canonical unitary in $C^*(G)$ associated with $g$.
Thus $V$ is an operator $C^*(G)$-bimodule, with the module
actions given by multiplication on the first factor.
Clearly the flip induces a $*$-isomorphism
\[
V \cong A \otimes^{\rm max}_{C^*(H)} C^*(G).
\]

Suppose that $(W,\Phi)$ is a unital abstract
$C^*$-algebra $G$-ification of $A$, with associated unital
$*$-homomorphism $\rho : C^*(G) \to W$.
Since $\rho$ and $\Phi$ have commuting ranges, the universal
property of the maximal $C^*$-algebra tensor product yields
a $*$-homomorphism
\[
C^*(G) \otimes^{\rm max} A \longrightarrow W,
\qquad c \otimes a \mapsto \rho(c)\Phi(a).
\]
Since $\Phi$ is an $H$-intertwiner, we have
\[
\rho(u_h) = \rho(u_h)\Phi(1_A)
= \Phi(h1_A) = \Phi(\alpha(u_h)),
\qquad h \in H.
\]
Thus $\rho|_{C^*(H)} = \Phi \circ \alpha$, so that the above
$*$-homomorphism annihilates the balancing ideal, and hence
induces a canonical $*$-homomorphism $q : V \to W$ satisfying
\[
q(\pi(g)\Pi(a)) = \rho(u_g)\Phi(a),
\qquad g \in G,\ a \in A.
\]
The surjectivity and uniqueness of $q$ follow immediately
from the density of the respective linear spans of the translates
in $W$ and $V$, and from the fact that Ran $q$ is closed.

Taking $W=A_G$ as in the paragraph following
Definition~\ref{def:cabs-Gif}, and composing $q$ with evaluation at $e$,
we obtain a complete contraction $L:V\to A$ with
\[
L\Pi=I_A,\qquad L(\pi(g)\Pi(a))=0
\quad (g\notin H,\ a\in A).
\]
Also $\pi(h)=\Pi(\alpha(u_h))\in Z(V)$ for $h\in H$.
Clearly $\Pi$ intertwines $H$, its range commutes with
$\pi(G)$, and its translates span densely. By the observation
following Definition~\ref{def:abs-Gif}, $(V,\Pi)$ is a
standard $C^*$-algebra $G$-ification of $A$. It is reasonable
since each $\sigma\in\Aut_H(G)$ induces a $*$-automorphism
of $C^*(G)$ fixing $C^*(H)$, and hence also of $V$.
\end{proof}

We put this in the language of Exel's theory of Fell bundles
\cite{Exel}. Indeed,
$V=C^*(G)\otimes^{\rm max}_{C^*(H)}A$
is a topologically $(G/H)$-graded $C^*$-algebra, with associated
Fell bundle $\mathcal B=\{B_{gH}:gH\in G/H\}$, where
\[
B_{gH}=\pi(g)\Pi(A)=u_g\otimes_{C^*(H)}A.
\]
This follows from the more general observation in the proof
of the following theorem.

\begin{thm} \label{uniqCGif}
Let $G$, $H$, $A$ and $V$ be as in Theorem {\rm \ref{unifCGif}}.  
Then 
 \begin{itemize} 
\item [(1)] Any abstract $C^*$-algebra $G$-ification $(W,\Phi)$ 
of $A$ is a $(G/H)$-graded $C^*$-algebra, and gives rise to 
the same Fell bundle over $G/H$ as $V$, up to isomorphism. 
If the $G$-ification is standard, then $W$ is topologically 
$(G/H)$-graded. 
\item [(2)]  
If in addition $G$ is amenable and $W$ is standard, then the canonical surjective 
$*$-homomorphism $q : V \to W$ of Theorem {\rm  \ref{unifCGif}} 
is a $*$-isomorphism.  Thus for discrete amenable $G$ there is a unique 
standard unital $C^*$-algebra $G$-ification of $A$.  In particular, 
$A_G \cong V$ as $C^*$-algebra $G$-ifications, where $A_G$ 
is as in the paragraph following Definition {\rm \ref{def:cabs-Gif}.} \end{itemize} 
\end{thm}

\begin{proof}
Indeed, the subspaces
\[
D_{gH} = g \, \Phi(A), \qquad gH \in G/H,
\]
are independent of the choice of representatives of the cosets,
and their algebraic direct sum is dense in $W$. Since $\Phi(A)$
commutes with $G$, it is easy to see that
\[
D_{gH}D_{g'H}\subseteq D_{gg'H},
\qquad (D_{gH})^*=D_{g^{-1}H}.
\]
Thus these subspaces give a $(G/H)$-grading of $W$.
In particular, taking $(W,\Phi)=(V,\Pi)$ gives the
grading of $V$ above.  Moreover, the canonical $*$-homomorphism
$q : V \to W$ of Theorem \ref{unifCGif} restricts to an
isometry of $B_{gH}$ onto $D_{gH}$, since
\[
\|q(\pi(g)\Pi(a))\| = \|g \, \Phi(a)\|
= \|\Phi(a)\| = \|a\| = \|\pi(g)\Pi(a)\|
\] 
for $g \in G$ and $a \in A$. 
Thus $q$ induces an isomorphism of the associated Fell bundles. 

If $W$ is standard, then the completely contractive 
projection in the definition of `standard'  extends by continuity to a completely
contractive projection of $W$ onto $\Phi(A)$ annihilating
$D_{gH}$ for $g\notin H$.   Hence the grading is topological by
\cite[Theorem~19.1 and Definition~19.2]{Exel}.
In particular, the grading of $V$ is topological by
Theorem~\ref{unifCGif}.

Finally, if $W$ is standard and $G$ is amenable, then so is $G/H$. Hence $\mathcal B$
is amenable by \cite[Theorem~20.7]{Exel}. Since the two topological
gradings give isomorphic Fell bundles, \cite[Theorem~19.5 and
Proposition~20.2]{Exel} give canonical identifications
\[
 V\cong C^*(\mathcal B)\cong C^*_{\rm red}(\mathcal B)\cong W .
\]
The resulting $*$-isomorphism agrees with $q$ on each fiber and
hence on $V$. In the real case apply the argument to the complexified
gradings and the complexification of $q$, and restrict to the real forms.
 The last assertion follows since $I(A_G)$ is standard by
Proposition~\ref{reasGtion} and is a $C^*$-algebra $G$-ification
by the discussion following Definition~\ref{def:cabs-Gif}.
\end{proof}

\subsection{Universal properties and extremal matrix norms} 

We now compare the matrix norms of operator space $G$-ifications.

\begin{thm}\label{gif:largest}
Let $G$ be a discrete amenable group, $H\leq Z(G)$, and let $X$ be
a central $H$-modular operator space. The canonical $G$-ification
$X_G$ has the largest matrix norms of all abstract operator space
$G$-ifications of $X$. More precisely, for every such $G$-ification
$(V,\Phi)$ there is a unique completely contractive $G$-bimodule map
$q:X_G\to V$ satisfying
\[
        q(\mathfrak E_X(x)\cdot g)=\Phi(x)g
            \qquad (x\in X,\ g\in G).
\]
The range of $q$ is dense in $V$.
\end{thm}

\begin{proof}
By Theorem~\ref{absco} we may realize $V$ concretely on a Hilbert space
$\mathcal K$, with the $G$-actions given by multiplication by a
unitary representation $\pi$ of $G$. Write $\Pi$ for the resulting
embedding of $X$. Set $A=\pi(G)'$. Then $\Pi(X)\subseteq A$ and
$\pi(h)\in Z(A)$ for $h\in H$. The action on $A$ is $h\cdot a=\pi(h)a$.
By Theorem~\ref{uniqCGif} we may identify $A_G$ with
$C^*(G)\otimes^{\rm max}_{C^*(H)}A$. The representation
of $C^*(G)$ and the inclusion of $A$ in $B(\mathcal K)$ have
commuting ranges. Their product respects the balancing relations,
and hence gives a $*$-homomorphism
\[
      M:A_G\longrightarrow B(\mathcal K),\qquad
      M(u_g\otimes a)=\pi(g)a .
\]
Using the representation $(\pi|_H,\Pi,\mathcal K)$ of $X$ and the
independence established after Lemma~\ref{mfg}, we identify $X_G$ completely
isometrically with the closed span of the $u_g\otimes\Pi(x)$ in $A_G$.
The restriction of $M$ to this subspace takes values in $V$ and sends
$u_g\otimes\Pi(x)$ to $\pi(g)\Pi(x)=\Pi(x)\pi(g)$. It is the required
completely contractive bimodule map. The  translates $\mathfrak E_X(x)\cdot g$ and $\Phi(x)g$ span
dense subspaces of $X_G$ and $V$, giving uniqueness of the map and
density of its range, respectively.
\end{proof}

\begin{thm}\label{thm:standardunique}
Let $G$ be a discrete group, $H\le Z(G)$, and let $X$ be a
central $H$-modular operator space. The canonical $G$-ification
$X_G$ has the smallest matrix norms of all standard abstract
operator space $G$-ifications of $X$. That is, if $(V,\Phi)$
is any such $G$-ification then there is a canonical completely
contractive $G$-bimodule map $V \to X_G$ taking 
\[ \Phi(x)g \longmapsto \fE_X(x)\cdot g,
\qquad x\in X,\ g\in G.
\]
If $G$ is amenable then this map is a surjective complete
isometry. Thus in this case $X$ admits a unique standard
abstract operator space $G$-ification, and every such
$G$-ification is reasonable.
\end{thm}

\begin{proof}
By Theorem~\ref{absco} we may assume that $V$ is a concrete
$G$-ification of $X$ on a Hilbert space $K$, with the
$G$-actions given by multiplication by a unitary representation
$\pi$ of $G$. We identify $X$ with $\Phi(X)$, and let
$P:V\to X$ be the completely contractive projection annihilating
$X\pi(G\setminus H)$, extending the projection in the
definition of standardness by continuity.

Let $g_1,\ldots,g_n$ be representatives of a finite number of distinct cosets
of $H$ in $G$, and write $u_i=\pi(g_i)$. We claim that
\[
\|[P(u_i^*vu_j)]_{i,j=1}^n\|\leq \|v\|,
\qquad v\in V.
\]
To see this, suppose that $\|v\|\leq 1$, and set
\[
U=[u_1\ \cdots\ u_n], \qquad D=U^*U, \qquad
C=P_n(U^*vU).
\]
We may assume that $c=\|C\|>0$, and put $A=C/c\in M_n(X)$.
Note that
\[
P_n(DA)=P_n(AD)=A,
\]
since the diagonal entries of $D$ are identities, and its
off-diagonal entries belong to $\pi(G\setminus H)$.

For $t>0$ put
\[
W_t=
\begin{bmatrix}
I-tD\\
\sqrt{2t}\,U
\end{bmatrix}.
\]
Then $W_t^*W_t=I+t^2D^2$, so that
\begin{align*}
\|(I-tD)A(I-tD)+2tU^*vU\|
&=\left\|W_t^*
\begin{bmatrix}
A&0\\
0&v
\end{bmatrix}
W_t\right\|\\
&\leq 1+t^2\|D\|^2.
\end{align*}
Applying $P_n$, we obtain
\[
\|(1-2t)A+2tC+t^2P_n(DAD)\|
\leq 1+t^2\|D\|^2.
\]
Since $C=cA$ and $\|A\|=1$, it follows that $1+t^2\|D\|^2$ dominates 
$$\|(1+2t(c-1))A+t^2P_n(DAD)\| \geq |1+2t(c-1)|-t^2\|P_n(DAD)\|,$$
which is $\geq 1+2t(c-1)-t^2\|D\|^2.$
Hence $1+2t(c-1)\leq 1+2t^2\|D\|^2$, and so $c-1\leq t\|D\|^2$.  Letting $t\to 0$ proves
the claim.

Now let $\Psi\in X_G^{\mathsf{f}}$ and let $v$ be the corresponding
element of $V$. Clearly
\[
P(u_i^*vu_j)=\Psi(g_i g_j^{-1}).
\]
Indeed under the identification of the algebraic direct sum with \(X_G^{\mathsf{f}}\),  \(P\) corresponds to evaluation at \(e\), and the left and right actions correspond to the usual translations. Thus
$$P(u_i^*vu_j)
=\big(\pi_X(g_i^{-1})(\Psi\cdot g_j)\big)(e) =(\Psi\cdot g_j)(g_i)=\Psi(g_i g_j^{-1}).$$ Hence
\[
\|[\Psi(g_i g_j^{-1})]_{i,j=1}^n\|\leq \|v\|.
\]
Taking the supremum over finite subsets of our fixed set $\{ g_j \}$ of
coset representatives, we obtain by Lemma~\ref{mfg} that
$\|\Psi\|_{X_G}\leq \|v\|$. Similarly at all matrix levels,
applying the argument above to $M_k(V)$ with $P_k$ and
$I_k\otimes \pi(\cdot)$ in place of $P$ and $\pi(\cdot)$.
Thus the canonical algebraic $G$-bimodule isomorphism
\[
\sideset{}{^{\mathsf{f}}}\bigoplus_{gH\in G/H}\Phi(X)g
\longrightarrow X_G^{\mathsf{f}},\qquad
\Phi(x)g\longmapsto\mathfrak E_X(x)\cdot g,
\]
is completely contractive, and hence extends by density
to a completely contractive $G$-bimodule map from $V$
into $X_G$ with dense range. This proves the first assertion.

If $G$ is amenable then the reverse matrix norm inequalities
follow from the preceding theorem. Thus the canonical map
above is a complete isometry, and hence is surjective since
its range is dense. The last assertion now follows from
Proposition~\ref{reasGtion}.
\end{proof}

{\bf Remark.} It follows that for any discrete group $G$,
and $A$ as in Theorem~\ref{unifCGif}, $A_G$ is the smallest
standard $C^*$-algebra $G$-ification of $A$, and is the unique
such $G$-ification with faithful canonical conditional
expectation. Indeed if $(W,\Phi)$ is any standard
$C^*$-algebra $G$-ification of $A$, then the canonical map
$r:W\to A_G$ in Theorem~\ref{thm:standardunique} is a
$*$-homomorphism, since this is clear on the span of the
$g\Phi(a)$. Thus $r$ is surjective since its range is dense.
Writing $E_W$ and $E_0$ for the canonical conditional
expectations on $W$ and $A_G$ respectively, identifying
their ranges with $A$, we have $E_W=E_0r$ by density.
Now $E_0$ is faithful by Lemma~\ref{mfg}, since all the
diagonal entries of the matrix corresponding to $T\in A_G$
are $E_0(T)$, and a positive operator matrix with zero
diagonal is zero. Hence $r$ is one-to-one if and only if
$E_W$ is faithful.

As an application of Theorem~\ref{thm:standardunique}
we have the following.

\begin{cor} \label{quot}
Suppose that $G$ is amenable and that $Y$ is a closed
$H$-invariant subspace of a complete central $H$-modular
operator space $X$. Then
\[
X_G/Y_G \cong (X/Y)_G
\]
completely isometrically.
\end{cor}

\begin{proof}
Let $q:X\to X/Y$ be the quotient map. Since $Y$ is closed and $H$-invariant, it is a $C^*(H)$-submodule of $X$, and hence $X/Y$ 
is a central $H$-modular operator space (see Theorem \ref{thm:CES} (2) and  \cite[3.1.10]{BLM}). By
Corollary~\ref{thm:Gif-map-isom}, $q_G:X_G\to(X/Y)_G$ is
completely contractive. Since $q_G$ annihilates $Y_G$, it induces a
complete contraction $u : X_G/Y_G\to(X/Y)_G$. Since $Y_G$ is a closed $G$-submodule of $X_G$, the quotient
$X_G/Y_G$ is a $G$-modular operator space.
 We have complete
contractions
\[
\begin{aligned}
j:X/Y&\to X_G/Y_G,
& x+Y&\longmapsto \fE_X(x)+Y_G,\\
L:X_G/Y_G&\to X/Y,
& \Psi+Y_G&\longmapsto\Psi(e)+Y,
\end{aligned}
\]
induced by the canonical inclusion and evaluation at $e$,
respectively. Indeed $\fE_X(Y)\subseteq Y_G$, and
$\Psi(e)\in Y$ if $\Psi\in Y_G$.
Clearly $j$ intertwines $H$, its range commutes with $G$,
and its translates span densely. Since $Lj=I_{X/Y}$ and
$L(gj(X/Y))=(0)$ for $g\notin H$, the observation following
Definition~\ref{def:abs-Gif} shows that $X_G/Y_G$ is a
standard $G$-ification of $X/Y$. By
Theorem~\ref{thm:standardunique} the above map $u$ is a surjective complete  isometry. 
\end{proof}

\subsection{Tensor product realizations of the canonical $G$-ification}
\label{gif:tensor}
Throughout this subsection $G$ is discrete and amenable, $H\leq Z(G)$,
and $X$ is a central $H$-modular operator space. 

For a right operator $B$-module $Y$ and a left operator
$B$-module $Z$, we write $Y\otimes_B Z$ for the algebraic
balanced tensor product. We write $Y\otimes^{\rm min}_B Z$
for the operator space quotient of $Y\otimes_{\rm min} Z$
by the closed linear span of
\[
   yb\otimes z-y\otimes bz
   \qquad y\in Y,\ b\in B,\ z\in Z.
\]
There is a canonical linear map from the algebraic balanced
tensor product into this quotient, with dense range.

\begin{thm}\label{gif:subgroup} If $G$ is amenable 
there is a completely isometric identification of abstract
$G$-ifications
\[
 C^*(G)\otimes^{\rm min}_{C^*(H)}X\ \cong\ X_G,\qquad
 u_g\otimes x\longmapsto\mathfrak E_X(x)\cdot g .
\]
\end{thm}
\begin{proof}
Write $Y=C^*(G)\otimes^{\rm min}_{C^*(H)}X$. Fix a completely
isometric central $H$-modular representation $(\theta,\rho,\mathcal H)$
of $X$ and set $\mathcal C=\theta(H)'$. Theorem~\ref{uniqCGif} and nuclearity
of $C^*(G)$ give
\[
 C^*(G)\otimes^{\rm min}_{C^*(H)}\mathcal C
 =C^*(G)\otimes^{\rm max}_{C^*(H)}\mathcal C
 \cong \mathcal C_G .
\]
Indeed, the two unbalanced norms agree and the same closed subspace
is factored out. The map $I_{C^*(G)}\otimes\rho$ respects the balancing
relations. It therefore induces a complete contraction from $Y$ into
$\mathcal C_G$ with values in its canonical copy of $X_G$. Denote this
map by $R$. We have $R(u_g \otimes x) = \fE(x) \cdot g$. 

Left and right multiplication on the first factor preserve the
balancing subspace since $C^*(H)$ is central in $C^*(G)$. Hence $Y$
is an operator $C^*(G)$-bimodule and $hy=yh$ for $h\in H$, $y\in Y$.
The map $j(x)=1\otimes x$ intertwines $H$ and satisfies $g j(x)=j(x)g$.
It is completely contractive, and $Rj=\mathfrak E_X$ is a complete
isometry. Thus $j$ is a complete isometry. The spaces $u_{g_i}\otimes X$
have dense span by balancing and density of the group algebra. Their
sum is direct, since applying $R$ to a finite relation gives the
corresponding relation in $X_G$.

Thus $(Y,j)$ is an abstract $G$-ification. Theorem~\ref{gif:largest}
gives a complete contraction $X_G\to Y$ inverse to $R$ on the dense
spans of the translates. By continuity the maps are inverse everywhere.
\end{proof}

Assuming $X$ nontrivial, let $\alpha:C^*(H)\to Z(X)$ be the $*$-homomorphism induced by
the action of $H$, and let $D=\alpha(C^*(H))$. We use the central
action of $D$ on $X$ on either side. Give $D$ the $H$-action
$h\cdot d=\alpha(u_h)d$. By Theorem~\ref{uniqCGif},
\[
        D_G\cong C^*(G)\otimes^{\rm max}_{C^*(H)}D .
\]
Note that if $X$ is $H$-ergodic then so is $D$.
Indeed, if $hd=d$ for all $h\in H$ and some $d\in D$,
then $h(dx)=dx$ for all $x\in X$ and $h\in H$.
Thus $dX=(0)$, so that $d=0$ since $D$ acts faithfully
on $X$. 

Write $w_g=u_g\otimes 1_D$. Since $1\otimes\alpha(u_h)=w_h$, the
canonical $*$-homomorphism $C^*(G)\to D_G$, $u_g\mapsto w_g$, is
surjective. In particular $D_G$ is nuclear. We identify $D$ with
$1\otimes D\subseteq Z(D_G)$.

\begin{thm}\label{gif:acting} 
There is a completely isometric identification of abstract
$G$-ifications
\[
    X\otimes^{\rm min}_D D_G\ \cong\ G(X),\qquad
    x\otimes w_{g_j}\longmapsto (I_m\otimes\rho(x))V_j .
\]
Here $V_j$ is as in Subsection {\rm \ref{mrep},} for a central $H$-modular
representation $(\theta,\rho,\mathcal H)$ of $X$. 
\end{thm}
\begin{proof} We first choose a central $H$-modular representation in which
the representation $\theta$ factors through $D$.
Indeed, since $D\subseteq Z(X)$, $X$ is a unital operator
$D$-bimodule with $dx=xd$ for $d\in D$ and $x\in X$.
By the Christensen--Effros--Sinclair representation theorem
(see \cite[Theorem~3.3.1]{BLM} and, in the real case,
\cite[Theorem~2.4 and the paragraph preceding Theorem~3.1]{BReal}),
we may choose a linear complete isometry $\rho:X\to B(\cH)$
and a faithful unital $*$-representation $\beta:D\to B(\cH)$
such that
\[
\rho(dx)=\beta(d)\rho(x)=\rho(x)\beta(d),
\qquad d\in D,\ x\in X.
\]
Setting $\theta(h)=\beta(\alpha(u_h))$ for $h\in H$, we obtain
a central $H$-modular representation $(\theta,\rho,\cH)$ of $X$
with
\[
\beta(D)=C^*(\theta(H))\subseteq Z(\cC),
\]
where $\cC=\theta(H)'$, since $H$ is abelian.

The map $w_g\mapsto u_g\otimes 1_{\mathcal C}$ gives a
$*$-homomorphism $D_G\to\mathcal C_G$ by the balanced description
above, using $\beta$ on the second factor. Its range commutes with
the copy of $\mathcal C$. Thus nuclearity of $D_G$ gives a
$*$-homomorphism $\mathcal C\otimes_{\rm min}D_G\to\mathcal C_G$
by multiplication. Restricting to $\rho(X)\otimes_{\rm min}D_G$
and balancing over $D$ gives a complete contraction
$R:X\otimes^{\rm min}_D D_G\to G(X)$ as stated, by Lemma~\ref{mfg}.
Indeed the image of $x\otimes w_{g_j}$ in $\mathcal C_G$ is
$u_{g_j}\otimes\rho(x)$, and the matrix norms are independent of
the chosen representation.

Multiplication on the second factor makes the quotient an operator
$C^*(G)$-bimodule, since $D$ is central in $D_G$. The two $H$-actions
agree. As in Theorem~\ref{gif:subgroup}, $R$ shows that
$x\mapsto x\otimes 1_{D_G}$ is completely isometric and that the translates
indexed by the cosets form a direct sum. Their span is dense since the
$w_g$ span a dense subspace of $D_G$. The copy of $X$ commutes with $G$,
and $x\otimes w_h=hx\otimes 1_{D_G}$ for $h\in H$. Hence this is an abstract
$G$-ification. Theorem~\ref{gif:largest} gives the inverse complete
contraction, as before.
\end{proof}

We collect the preceding identifications.

\begin{cor}\label{gif:four}
Let $G$ be a discrete amenable group, $H\leq Z(G)$, and let $X$ be
a real or complex central $H$-modular operator space. Let $D$ be the
image of $C^*(H)$ in $Z(X)$, and set $m=|G/H|$. The following four
spaces may be identified completely isometrically as abstract
$G$-ifications of $X$.
\begin{enumerate}
\item The convolution space $I(X_G)\subseteq B(\mathcal H_G)$ associated
with any completely isometric central $H$-modular representation
$(\theta,\rho,\mathcal H)$ of $X$.
\item The matrix space $G(X)\subseteq M_m(X)$ of Subsection~{\rm {\ref{mrep}}}. 
\item The balanced tensor product $C^*(G)\otimes^{\rm min}_{C^*(H)}X$.
\item The balanced tensor product $X\otimes^{\rm min}_D D_G$.
\end{enumerate}
\end{cor}

\begin{proof} These follow from Lemma~\ref{mfg} and Theorems~\ref{gif:subgroup} and~\ref{gif:acting}.
More explicitly, for $x\in X$ the corresponding translates in the
four spaces, in the order listed above, are
\[
 I(\mathfrak E_X(x)\cdot g_j),\qquad
 (I_m\otimes\rho(x))V_j,\qquad
 u_{g_j}\otimes x,\qquad x\otimes w_{g_j}.
\]
Their linear spans are dense in the respective spaces.
\end{proof}

{\bf Remark.} Similarly, Proposition~5.6 and Theorem~5.7 of \cite{BK}
remain valid for arbitrary discrete groups $G$, using the
canonical $G$-ifications, without any amenability,
admissibility or ergodicity assumptions.
For the former, one may use compression to the summand
of the induced Hilbert space supported on $Z(G)$,
and observe that extension by zero corresponds to a
direct sum of copies of the original convolution operator.
For the latter, one may use the usual unitary implementing
induction in stages, which intertwines both the
representations of $G$ and the pointwise actions of $X$.
We leave the details to the reader. 

\section{Examples}  \label{Examples}   We describe $X_G$ in five examples and show how to
recover the coefficients in a $G$-ification $(V,\Phi)$
of $X$. By translation
it suffices to do this for the identity coefficient.
Since each $G$ is amenable, complete contractivity of the
identity coefficient projection suffices for uniqueness
by Theorem~\ref{thm:standardunique}. 

The first three examples illustrate the three possibilities for an
infinite group $G$, namely that $H$ is finite, that $H$ has finite
index, and that both $H$ and $G/H$ are infinite. The last two examples
illustrate the first and third of these possibilities in the
nonabelian setting.

In the first three examples we assume that $(V,\Phi)$ is
$\Gamma$-reasonable for the abelian group $\Gamma$ specified in
each case. Thus the relabellings $\Phi(x)g\mapsto\Phi(x)\sigma(g)$,
$\sigma\in\Gamma$, are complete isometries. In the first example
the finite averages eventually give the coefficient projection
exactly on each finite sum. In the second we need a limiting argument.
In the third, averaging leaves unwanted terms, and a spectral
projection in an extra coordinate removes them without diminishing
the norm of the desired coefficient.

In the last two examples the argument works in \emph{every}
$G$-ification. Indeed, here we may take $\Gamma=\operatorname{Inn}(G)$,
and every $G$-ification is automatically $\operatorname{Inn}(G)$-reasonable,
since for each $s\in G$ the relabelling $\Phi(x)g\mapsto\Phi(x)sgs^{-1}$
is implemented by the complete isometry $w\mapsto sws^{-1}$.

Throughout, the operator spaces are complex and complete, and the
identifications are completely isometric and preserve the indicated
translates. We write $u_g$ for the canonical group unitaries.
The uniqueness assertions for the infinite groups also follow
from \cite[Theorem~3.3 and Corollary~3.4]{GifII}.

\begin{example}[A finite central subgroup of infinite index]\label{five:first}
How much symmetry is needed to ensure uniqueness of the reasonable
$G$-ification? In this example $\operatorname{Aut}_H(G)$ contains a
free group on two generators, so that the amenability hypothesis on
this group in Theorem~\ref{int} fails. Nevertheless, requiring
reasonableness with respect to a countable abelian subgroup already
determines all the matrix norms of the $G$-ification.

Let $p$ be a prime, $G_0=\bigoplus_{j\geq1}\bZ_p$, $G=\bZ_p\oplus G_0$
and $H=\bZ_p\oplus\{0\}$. Since the free group $F_2$ on two generators is countably
infinite, we may reindex the standard basis of $G_0$ (viewing this as a vector space over the finite field 
$\mathbb F_p = \bZ_p$) as $(e_w)_{w\in F_2}$. The maps
$T_s(e_w)=e_{sw}$, $s,w\in F_2$, extend linearly to
automorphisms of $G_0$ and give a faithful action of
$F_2$ on $G_0$. Extending these automorphisms by the
identity on $H$ embeds $F_2$ in $\operatorname{Aut}_H(G)$,
so that the latter group is nonamenable.

We now exhibit a countable abelian subgroup $\Gamma$ of
$\operatorname{Aut}_H(G)$ for which $(G,H)$ is
$\Gamma$-admissible. Returning to the original indexing
of the basis of $G_0$, for $b=(b_j)\in G_0$ define
\[
 \sigma_b(a,y)=(a+b\cdot y,y),\qquad
 b\cdot y=\sum_j b_jy_j\in\bZ_p,
\]
where $a\in\bZ_p$ and $y=(y_j)\in G_0$.
These automorphisms fix $H$ pointwise and
$\sigma_b\sigma_c=\sigma_{b+c}$. Thus
$\Gamma=\{\sigma_b:b\in G_0\}$ is a countable abelian
subgroup of $\operatorname{Aut}_H(G)$.
If $(a,y)\notin H$, choose $j$ with $y_j\ne0$.
For any $h\in\bZ_p$, taking $b=hy_j^{-1}e_j$ gives
\[
 \sigma_b(a,y)=(a+h,y)=(a,y)+(h,0),
\]
proving $\Gamma$-admissibility.

\smallskip\noindent
\textit{The canonical $G$-ification.}
Let $X\subseteq B(\mathcal H)$ be nonzero, put
$\zeta=e^{2\pi i/p}$ and let $a\in H$ act by $ax=\zeta^a x$.
Using the representatives $(0,t)$ we identify
$\mathcal H_G$ with $\ell^2(G_0)\otimes_2\mathcal H$,
so that $\fE_X(x)\cdot(a,y)$ corresponds to
$\zeta^a\lambda_{G_0}(y)\otimes x$.
Let $\Omega=\widehat{G_0}\cong\prod_{j\geq1}\bZ_p$
with normalized Haar measure $\mu$. Since $G_0$ is abelian, the Fourier transform gives a
$*$-isomorphism $C_r^*(G_0)\cong C(\Omega)$ taking
$\lambda_{G_0}(y)$ to the function $\omega\mapsto\omega(y)$.
Thus completely isometrically
\[
 X_G\cong C_r^*(G_0)\otimes_{\min}X
 \cong C(\Omega)\otimes_{\min}X\cong C(\Omega,X),
\]
with
\[
 \fE_X(x)\cdot(a,y)\longmapsto
 [\,\omega\mapsto\zeta^a\omega(y)x\,].
\]

Writing $\chi_b(y)=\zeta^{b\cdot y}$ gives $(\sigma_b f)(\omega)=
f(\omega\chi_b)$. The $\chi_b$ form a dense subgroup of $\Omega$, since
their values on any finite set of coordinate generators can be prescribed
arbitrarily among the $p$th roots of unity. Thus the fixed points are the constant functions, and the
coefficient projection sends $f$ to the constant function $\int_\Omega f\,d\mu$.

\smallskip\noindent
\textit{Standardness and uniqueness.}
In any $\Gamma$-reasonable $G$-ification $(V,\Phi)$ let $A_m$ be the
average of the complete isometries induced by $\sigma_b$ for
$b\in B_m=\bigoplus_{j=1}^m\bZ_p$. Since $\sigma_b(0,y)=(b\cdot y,y)$,
\[
 A_m\big(\Phi(x)\cdot(0,y)\big)=
 \left(p^{-m}\sum_{b\in B_m}\zeta^{b\cdot y}\right)\Phi(x)\cdot(0,y).
\]
For $y=0$ the factor is one. If $y_j\ne0$ for some $j\le m$, summing
over $b_j$ gives zero. Thus on each matrix of finite sums $A_m$ extracts
the identity coefficient for all sufficiently large $m$. This proves
standardness and hence uniqueness among $\Gamma$-reasonable $G$-ifications.
\end{example}

\ifdefined\FiveBreak\FiveBreak\fi 
\begin{example}[An infinite central subgroup of index $p$]\label{five:second}
By interchanging the roles of the two summands in the preceding
example we obtain a rather different phenomenon. Although there are
now only $p$ cosets, every finite subgroup of $H$ fixes an infinite
dimensional subspace of $X$, whereas $H$ itself fixes only zero.
The averages used to recover the coefficient projection converge
pointwise in norm, but fail to converge in operator norm.

Keep $p$, $\zeta$, $G_0$ and $G=\bZ_p\oplus G_0$ as above, but now
take $H=\{0\}\oplus G_0$, which we identify with $G_0$
via $(0,h)\mapsto h$. For $b\in G_0$ put $\rho_b(a,y)=(a,y+ab)$.
These automorphisms fix $H$ pointwise and $\rho_b\rho_c=\rho_{b+c}$.
If $a\ne0$ and $h\in H$, then $b=a^{-1}h$ gives
$\rho_b(a,y)=(a,y+h)$. Hence $(G,H)$ is $\Gamma$-admissible for
$\Gamma=\{\rho_b:b\in G_0\}$.

\smallskip\noindent
\textit{The canonical $G$-ification.}
Represent $X=c_0(\mathbb N)$ diagonally on $\mathcal H=\ell^2(\mathbb N)$
and define
\[
       (hx)_j=\zeta^{h_j}x_j,\qquad
       \theta(h)=\operatorname{diag}(\zeta^{h_j})_{j\geq1}.
\]
Taking $h=e_j$ shows that the $j$th coordinate of any $H$-fixed
vector is zero, both in $X$ and in $\mathcal H$. On the other hand,
if $J$ is a finite subgroup of $H$, the union of the supports of
its elements is finite. Thus $J$ fixes every coordinate vector $e_j$
outside this finite set.

Let $s=(1,0)$ and use the representatives $ts$, $t\in\bZ_p$. On
$\mathcal H_G=\ell^2(\bZ_p)\otimes_2\mathcal H$ we have
\[
 \pi_{\mathcal H}(a,h)(\delta_t\otimes\xi)=
               \delta_{t+a}\otimes\theta(h)\xi .
\]
Thus $\fE_X(x)\cdot(as)$ corresponds to
$\lambda_{\bZ_p}(a)\otimes x$. As in the preceding example,
the Fourier transform gives completely isometrically
\[
 X_G\cong C^*(\bZ_p)\otimes_{\min}X
 \cong \ell^\infty(\bZ_p,X),
\]
where
\[
 T=\sum_{a\in\bZ_p}\fE_X(x_a)\cdot(as)
 \longmapsto (f_r)_{r\in\bZ_p},\qquad
 f_r=\sum_{a\in\bZ_p}\zeta^{ra}x_a.
\]
By Fourier inversion
$x_a=p^{-1}\sum_{r\in\bZ_p}\zeta^{-ra}f_r$.
For $p=2$ this takes
$\left[\begin{smallmatrix}x_0&x_1\\x_1&x_0\end{smallmatrix}\right]$
to $(x_0+x_1,x_0-x_1)$.

The translate $\fE_X(x)\cdot(a,h)$ corresponds to $(\zeta^{ra}hx)_r$.
Replacing $h$ by $h+ab$ changes $ra+h_j$ to $(r+b_j)a+h_j$. Thus
\[
 (f\cdot(a,h))_r(j)=\zeta^{ra+h_j}f_r(j),\qquad
             (\rho_b f)_r(j)=f_{r+b_j}(j).
\]
Since $b_j$ is arbitrary, the $\Gamma$-fixed points are exactly the
diagonal tuples $(x,\ldots,x)$. The coefficient projection replaces
every entry by $x_0=p^{-1}\sum_r f_r$.

\smallskip\noindent
\textit{Standardness and uniqueness.}
In any $\Gamma$-reasonable $G$-ification $(V,\Phi)$ let $A_m$ be the
average of the complete isometries induced by $\rho_b$ for $b\in B_m$
as before. These averages fix $\Phi(X)$. For $a\ne0$ the average
of $\zeta^{ab_j}$ is zero for $j\le m$ and one for $j>m$. Consequently
\[
 A_m\big(\Phi(x)\cdot(as)\big)=\Phi(x^{(m)})\cdot(as),\qquad
 x^{(m)}=(\underbrace{0,\ldots,0}_m,x_{m+1},x_{m+2},\ldots).
\]
Now $\|x^{(m)}\|=\sup_{j>m}|x_j|\to0$ since $x\in c_0(\mathbb N)$.
The same holds for matrices over $c_0$. Thus on matrices of finite
sums the averages converge in norm to the coefficient projection $P$
onto $\Phi(X)$. Since the $A_m$ are complete contractions, density gives
a completely contractive extension $P$ and $A_m v\to Pv$ for every
$v\in V$. This proves standardness and hence uniqueness.

Fix $a\ne0$ and for each $m$ put $w_m=\Phi(e_{m+1})\cdot(as)$. This is
a unit vector since $\Phi$ and translation by $as$ are isometries.
The $(m+1)$st coordinate is untouched by the average, so $A_m w_m=w_m$,
whereas $P w_m=0$ because $as\notin H$. Hence
\[
                   \|A_m-P\|\geq\|(A_m-P)w_m\|=1
                   \qquad\text{for every }m .
\]
\end{example}

\begin{example}[A nonsplit extension with $H$ and $G/H$ infinite]\label{five:third}
We give an example in which uniqueness of the reasonable $G$-ification
fails at every finite stage of an increasing union, yet holds for the
union. In fact, at each finite stage there is a continuum of reasonable
$G_n$-ifications of $C^*(H_n)$, but only the canonical matrix norms
extend even one stage further, to a reasonable $G_{n+1}$-ification
of $C^*(H_{n+1})$.

Let $p$ be a prime. Consider the discrete abelian group
$G=\bigoplus_{j\geq1}\bZ_{p^2}$ and identify
$H=\bigoplus_{j\geq1}\bZ_p$ with $pG$ by $(h_j)\mapsto(ph_j)$.
Reduction modulo $p$ gives $G/H\cong H$. The extension does not
split, since every $g\notin H$ has order $p^2$ whereas every nonzero
element of $G/H$ has order $p$.

Put $\bar g_j=g_j\bmod p$ and let $B=\bigoplus_{j\geq1}H$.
For $b=(b_j)\in B$ define
\[
                     \sigma_b(g)=g+\sum_j\bar g_j b_j .
\]
These maps fix $H$ pointwise and preserve each $\bar g_j$, so
$\sigma_b\sigma_c=\sigma_{b+c}$. If $g\notin H$, choose $j$ with
$\bar g_j\ne0$. Given $h\in H$ take $b_j=\bar g_j^{-1}h$ and all
other entries zero. Then $\sigma_b(g)=g+h$. Thus $(G,H)$ is
$\Gamma$-admissible for the abelian group $\Gamma=\{\sigma_b:b\in B\}$.

\smallskip\noindent
\textit{The canonical $G$-ification.}
Take $X=C^*(H)$ with $hx=u_hx$. The left regular representation on
$\ell^2(H)$ is faithful by amenability. Its invariant vectors are
constant, hence zero since $H$ is infinite. Thus $X$ is $H$-ergodically
representable. Since $G$ and $\Gamma$ are abelian, hence amenable,
\cite[Theorem~3.3]{GifII} gives uniqueness of the $\Gamma$-reasonable
$G$-ification and in particular of the reasonable one.

The representation of $G$ induced from the left regular
representation of $H$ is the left regular representation
of $G$. Indeed, for a transversal $S$ of $G/H$ the
identification is given by
$\delta_s\otimes\delta_h\mapsto\delta_{s+h}$
for $s\in S$, $h\in H$.
Since $\fE_X(1)=I$, it follows that completely isometrically
\[
 X_G\cong C^*_r(G)=C^*(G),\qquad
 \fE_X(u_h)\cdot g\longmapsto u_{g+h}.
\]
Compression to $\ell^2(H)$ keeps $u_g$ for $g\in H$ and annihilates it
otherwise. In Fourier coordinates write $z\in\widehat G$ as $(z_j)$,
where $z_j=z(e_j)$. Since $pe_j$ generates the $j$th summand of $H$,
restriction to $H$ sends $(z_j)$ to $(z_j^p)$. Thus
\[
 (\fE_X(f)\cdot g)(z)=z(g)f((z_j^p)_j),\qquad f\in C(\widehat H).
\]

\smallskip\noindent
\textit{What happens at the finite stages?}
Put $G_n=\bigoplus_{j=1}^n\bZ_{p^2}$, $H_n=pG_n$ and
$X_n=C^*(H_n)$ for $n\ge1$. Now $|H_n|^{-1}\sum_{h\in H_n}u_h$
is a nonzero $H_n$-fixed vector in $X_n$, so the preceding uniqueness
theorem no longer applies.

Let $r_n:\widehat G_n\to\widehat H_n$ be restriction. Each character of
$H_n$ has $p^n$ extensions, with $p$ choices for its value at each $e_j$.
For $0<t\le1$ let $w_t$ be one on $\widehat G_n$ except at the trivial
character $\varepsilon$, where its value is $t$. Keep both multiplication
actions of $G_n$ on $C(\widehat G_n)$ and put
\[
 j_t(f)=w_t(f\circ r_n),\qquad f\in C(\widehat H_n)=X_n .
\]
Each fiber of $r_n$ contains a point where $w_t=1$, so taking the
maximum on each fiber shows that $j_t$ is completely isometric.
One can show that $(C(\widehat G_n),j_t)$ is a reasonable
$G_n$-ification of $X_n$. The norm of the following formal sum
distinguishes these $G_n$-ifications. Indeed, averaging $z(g)$ over
$g\in G_n$ gives one if $z=\varepsilon$ and zero otherwise, so
\[
 \left\|\frac1{|G_n|}\sum_{g\in G_n}j_t(1)\cdot g\right\|
 =\|w_t1_{\{\varepsilon\}}\|=t .
\]

\smallskip\noindent
\textit{Which norms extend to the next stage?}
Let $(V,\Phi)$ be a reasonable $G_{n+1}$-ification of $X_{n+1}$.
Since $G_n\cap H_{n+1}=H_n$, distinct $H_n$-cosets remain distinct
at the next stage. Choose a transversal $F$ for $G_n/H_n$ containing
$0$ and put
$Y=\sum_{g\in F}\Phi(x_g)\cdot g$, with $x_g\in X_n$.
The new coordinate supplies an element $h=pe_{n+1}$ unused by
the coefficients. Average the relabellings induced by $\sigma_b$
with $b_j=s_jh$ for $j\le n$ and $b_j=0$ otherwise, over $s\in\bZ_p^n$.
For $0\ne g\in F$, the sum $\sum_{j=1}^n s_j\bar g_j$ takes every
value in $\bZ_p$ equally often. Thus the average is
\[
 \Phi(x_0)+\sum_{0\ne g\in F}\Phi(dx_g)\cdot g,\qquad
 d=\frac1p\sum_{r\in\bZ_p}u_{rh}.
\]
Put $q=1-d$. Since $H_{n+1}=H_n\oplus\langle h\rangle$, we have
\[
 C^*(H_{n+1})\cong C^*(H_n)\otimes_{\min}C^*(\langle h\rangle).
\]
Under this identification $x\in X_n$ corresponds to $x\otimes1$
and $d$ to $1\otimes d_0$, where $d_0$ is the projection for the
trivial character of $\langle h\rangle$. Thus $qx$ corresponds to
$x\otimes(1-d_0)$. Since $1-d_0$ is a nonzero projection,
$x\mapsto qx$ is completely isometric on $X_n$.
Moreover, $q$ acts completely contractively on $V$ by its
$C^*(G_{n+1})$-module structure, and $q\Phi(x)=\Phi(qx)$
by $H_{n+1}$-equivariance. Since $qd=0$, applying $q$ to the
average leaves only $\Phi(qx_0)$. The relabellings are complete
isometries by reasonableness, so at every matrix level
\[
 \|x_0\|=\|\Phi(qx_0)\|\le\|Y\|.
\] 
Thus the restriction to the span of $\Phi(X_n)\cdot G_n$ is standard,
so by
Theorem~\ref{thm:standardunique} its matrix norms are the canonical ones.
These do extend, by the inclusion $C^*(G_n)\subset C^*(G_{n+1})$.
\end{example}

\begin{example}[A lamplighter action on the CAR algebra]\label{five:lamp}
The $G$-ification of the scalars can be a crossed product of the CAR
algebra by the lamplighter group. In this example it is unique. We
can recover the identity coefficient of any finite sum of translates
by averaging over a finite group, even when the sum involves a shift
of infinite order.

\smallskip\noindent
\textit{The group.}
Let $K$ be the discrete lamplighter group
\[
 K=\bZ_2\wr\bZ=\left(\bigoplus_{j\in\bZ}\bZ_2\right)\rtimes\bZ,
 \qquad (f,n)(f',n')=(f+S^nf',n+n'),
\]
where $f,f'\colon\bZ\to\bZ_2$ are finitely supported and
$(S^nf)(j)=f(j-n)$. Here $f$ specifies which lamps to switch
and $n$ the displacement of the lamplighter. The shift $(0,1)$ has
infinite order. Every torsion element maps to zero under
$(f,n)\mapsto n$, so every nonidentity element of finite order has
order two.

Let $I$ be the disjoint union of countably infinitely many copies of
each $K/\langle s\rangle$, $s\in K\setminus\{e\}$, with $K$ acting
by left translation. For $i$ in such a copy choose $r_i\in K$ with
$i=r_i\langle s\rangle$, taking $r_i=e$ at the base point. Write
\[
 kr_i=r_{ki}s^m,\qquad c(k,i)=m\bmod 2 .
\]
The parity of $m$ is well defined by the observation about torsion.
For each $k\ne e$ there are infinitely many $i$ with $ki=i$ and
$c(k,i)=1$, since every base point in a copy of $K/\langle k\rangle$
has this property.

Let $V=\bigoplus_{i\in I}\bZ_2$ with standard basis $(e_i)_{i\in I}$.
Define the Heisenberg group $N=V^2\times\bZ_2$ by
\[
 (x,y,z)(u,v,w)=(x+u,y+v,z+w+x\cdot v),
 \qquad x\cdot v=\sum_i x_iv_i .
\]
One can show that $c(k\ell,i)=c(k,\ell i)+c(\ell,i)$ in $\bZ_2$
and that the maps
\[
 \beta_k(x,y,z)=\left(kx,ky,z+\sum_i c(k,i)x_i\right),
 \qquad ke_i=e_{ki},
\]
define an action of $K$ on $N$ by automorphisms. Put $G=N\rtimes_\beta K$, $t=(0,0,1)$ and $H=\langle t\rangle$.
Since $t\in Z(N)$ and $\beta_k(t)=t$, we have $H\le Z(G)$.
Also $G$ is amenable since $N$ is nilpotent and $K$ is solvable.

One can show that for every $g\notin H$ there is a $b\in N$ with
$b^{-1}gb=gt$. Thus $H=Z(G)$ has order two and infinite index, and
$(G,H)$ is $\operatorname{Inn}(G)$-admissible.

\smallskip\noindent
\textit{The $G$-ification.}
Let $t$ act on $X=\mathbb C$ by $-1$. This action on the
one-dimensional Hilbert space has no nonzero fixed vector.
Hence by \cite[Corollary~3.4]{GifII} every $G$-ification of $X$
is standard and the $G$-ification is unique up to complete isometry.

In $C^*(G)$ put $P=(1-u_t)/2$, so that $Pu_t=-P$.
Since $u_t$ acts on $\mathbb C$ as $-1$, balancing over
$C^*(H)$ simply amounts to factoring out the summand
$(1-P)C^*(G)$. Thus by Theorem~\ref{gif:subgroup},
completely isometrically, \[
 \mathbb C_G\cong C^*(G)\otimes^{\min}_{C^*(H)}\mathbb C
 \cong PC^*(G),\qquad \fE_{\mathbb C}(1)\cdot g\longmapsto Pu_g .
\]
The coefficient projection is $A\mapsto 2\tau_G(A)P$, since the canonical
trace satisfies $\tau_G(P)=1/2$ and $\tau_G(Pu_g)=0$ for $g\notin H$.

Put $U_i=Pu_{(e_i,0,0)}$ and $W_i=Pu_{(0,e_i,0)}$.
These are selfadjoint unitaries in $PC^*(N)$ with $U_iW_i=-W_iU_i$,
and distinct pairs commute. One can show that each pair generates
a copy of $M_2(\mathbb C)$, that $PC^*(N)$ is their infinite tensor
product, the CAR algebra, and that
\[
 \mathbb C_G\cong\left(\bigotimes_{i\in I}M_2(\mathbb C)\right)
 \rtimes_\alpha K,\qquad
 \alpha_k(U_i)=(-1)^{c(k,i)}U_{ki},\quad \alpha_k(W_i)=W_{ki}.
\]

\smallskip\noindent
\textit{Finite averaging.}
In any $G$-ification $(W,\Phi)$, if $b\in N$ satisfies $b^{-1}gb=gt$, then
$b^{-1}\Phi(1)gb=-\Phi(1)g$. For every finite sum
$w=\sum_{g\in E}\Phi(\lambda_g)g$, where $E$ consists of representatives
of distinct $H$-cosets and contains $e$, there is a finite subgroup
$F\le N$ such that
\[
 \frac{1}{|F|}\sum_{b\in F} b^{-1}wb=\Phi(\lambda_e).
\]
Indeed, one may take $F$ to be generated by one such $b$ for each
$g\in E\setminus\{e\}$. This subgroup of $N$ is finite since products
introduce no new coordinates, even if $E$ contains elements of infinite
order.  Indeed, for each $g\in E\setminus\{e\}$ choose
$b_g\in F$ with $b_g^{-1}gb_g=gt$. Replacing $b$ by
$b_gb$ in the average of the $g$-term shows that
this average equals its negative, hence is zero.
The same $F$ works for all entries of a matrix of sums supported on $E$.
\end{example} 

\ifdefined\FiveBreak\FiveBreak\fi
\begin{example}[The discrete rational Heisenberg group]\label{five:rat}
In the preceding example we recovered the identity coefficient by
averaging over suitable finite subgroups. The group in the present
example has no nontrivial finite subgroups. Nevertheless, for any
nontrivial character of its center, we can recover the identity
coefficient of each finite sum as the limit of averages of powers
of a single suitably chosen conjugation. The $G$-ification is unique
without any reasonableness assumption.

Let $G$ be the discrete rational Heisenberg group
\[
 G=\operatorname{UT}_3(\mathbb Q)
  =\left\{\begin{pmatrix}1&x&z\\0&1&y\\0&0&1\end{pmatrix}
                   : x,y,z\in\mathbb Q\right\}.
\]
Writing this matrix as $(x,y,z)$, we have
$(x,y,z)(u,v,w)=(x+u,y+v,z+w+xv)$. Put $h_c=(0,0,c)$.
For $g=(x,y,z)$ and $b=(u,v,w)$ we have $b^{-1}gb=gh_{xv-uy}$.
Thus $H=Z(G)=\{h_c:c\in\mathbb Q\}\cong\mathbb Q$ and
$G/H\cong\mathbb Q^2$. Both groups are torsion free, so $G$ is
torsion free. If $g\notin H$ and $c\in\mathbb Q$, take
$(u,v)=(0,c/x)$ when $x\ne0$ and $(u,v)=(-c/y,0)$ otherwise.
Then $b^{-1}gb=gh_c$, proving $\operatorname{Inn}(G)$-admissibility.
Both $G$ and $\operatorname{Inn}(G)$ are amenable since $G$ is nilpotent.

\smallskip\noindent
\textit{The canonical $G$-ification.}
Let $X\subseteq B(\mathcal H)$ be a nonzero complex operator space
and let $h_cT=\chi(c)T$, where $\chi$ is a nontrivial character of
$\mathbb Q$. For instance, $\chi(c)=e^{2\pi i\sqrt2 c}$ is faithful,
since $\sqrt2 c\in\bZ$ for rational $c$ forces $c=0$. In general
the representation $\theta(h_c)=\chi(c)I$ has no nonzero fixed vector.

For $a=(x,y)$ and $d=(u,v)$ in $\mathbb Q^2$ put $s(a)=(x,y,0)$.
Since $s(a)s(d)=s(a+d)h_{xv}$, the corresponding scalar cocycle is
$\omega(a,d)=\chi(xv)$. Define unitaries on $\ell^2(\mathbb Q^2)$
by $L_a\delta_d=\omega(a,d)\delta_{a+d}$. On basis vectors we obtain
\[
 L_aL_d=\omega(a,d)L_{a+d},\qquad
 L_a^*=\overline{\omega(a,-a)}L_{-a}.
\]
Although $G/H$ is abelian, $L_{(c,0)}$ and $L_{(0,1)}$ do not commute
when $\chi(c)\ne1$, since
$L_{(c,0)}L_{(0,1)}=\chi(c)L_{(0,1)}L_{(c,0)}$.

The closed linear span of the $L_a$ is the reduced twisted group
$C^*$-algebra $C_r^*(\mathbb Q^2,\omega)$. Since
$(x,y,z)s(d)=s(a+d)h_{z+xv}$, under the identification of
$\mathcal H_G$ with $\ell^2(\mathbb Q^2)\otimes_2\mathcal H$
we have
\[
 \pi_{\mathcal H}(x,y,z)(\delta_d\otimes\xi)
 =\chi(z+xv)\delta_{a+d}\otimes\xi.
\]
Thus $\pi_{\mathcal H}(x,y,z)=\chi(z)L_a\otimes I$ and
$\fE_X(T)$ corresponds to $I\otimes T$. Taking closed linear
spans gives completely isometrically
\[
 X_G\cong C_r^*(\mathbb Q^2,\omega)\otimes_{\min}X,\qquad
 \fE_X(T)\cdot(x,y,z)\longmapsto\chi(z)L_{(x,y)}\otimes T .
\]
For a finite sum $\sum_a L_a\otimes T_a$ the $(r,d)$ entry is
$\omega(r-d,d)T_{r-d}$. In particular, the $(r,0)$ entry is $T_r$,
so the column at $0$ recovers all the coefficients. Compression to
the $(0,0)$ entry followed by the diagonal embedding gives the
completely contractive projection onto $\fE_X(X)$.

\smallskip\noindent
\textit{Standardness and uniqueness.}
Since $G$ is amenable, $(G,H)$ is $\operatorname{Inn}(G)$-admissible
and $X$ is $H$-ergodically representable, it follows from
\cite[Corollary~3.4]{GifII} that every $G$-ification of $X$ is
standard and that the $G$-ification is unique up to complete isometry.

We give a direct averaging argument for this.
In any $G$-ification $(V,\Phi)$ consider a sum
$Y=\sum_{a\in F}\Phi(T_a)s(a)$, where $F\subset\mathbb Q^2$ is
finite and contains $0$. Choose $k\in\bZ$ such that
$r_a=kx-y\ne0$ for every $a=(x,y)\in F\setminus\{0\}$,
avoiding finitely many values of $k$. Choose a positive integer
$M$ such that $M/r_a\in\bZ$ for all such $a$, for example the
product of the absolute values of their numerators.
Choose $c\in\mathbb Q$ with $\chi(c)\ne1$ and put
$b=(u,v,0)=(c/M,kc/M,0)$. Then $xv-uy=cr_a/M$, so
\[
 \chi(xv-uy)^{M/r_a}=\chi(c)\ne1.
\]
Hence $\chi(xv-uy)\ne1$ for every such $a$.
Since $\Phi(T_a)$ commutes with $b$ and
$b^{-1}s(a)b=s(a)h_{xv-uy}$, the geometric sum formula gives
\[
 \frac1m\sum_{j=0}^{m-1}b^{-j}Yb^j
 =\sum_{a=(x,y)\in F}\left(\frac1m\sum_{j=0}^{m-1}
       \chi(xv-uy)^j\right)\Phi(T_a)s(a)
 \ \longrightarrow\ \Phi(T_0).
\]
Each average is completely contractive, and taking the same $F$
for all entries of a matrix of finite sums gives a common $b$.
Thus the identity coefficient projection is completely contractive,
proving standardness and hence uniqueness by
Theorem~\ref{thm:standardunique}.

The choice of $b$ must in general depend on $F$. Indeed, if
$b\notin H$, conjugation by $b$ fixes $\Phi(X)b$ pointwise,
whereas the coefficient projection annihilates this translate.
A central $b$ fixes everything.

Interestingly, if we replace $\mathbb Q$ by $\mathbb Z$, the pair
is no longer admissible. Indeed, $(u,v,w)^2=(2u,2v,2w+uv)$, so
$(2,0,0)$ is a square whereas $(2,0,1)$ is not. Thus no automorphism
can take $(2,0,0)$ to $(2,0,1)$. See \cite[Example~9.2]{GifII} for
more on the integer Heisenberg group.

In the Remark following that example the rational Heisenberg
group is exhibited as an increasing union of subgroups $G_n$
isomorphic to the integer Heisenberg group. For a suitable
nontrivial central character, for instance $\chi(c)=e^{2\pi ic}$,
uniqueness of the reasonable $G_n$-ification fails at
\emph{every} stage, although the $G$-ification is unique.
\end{example}

\section{Acknowledgements.}

We thank Mehrdad Kalantar for very many discussions and questions on various topics considered in this paper.  At a late stage of the process he also 
helped with the Examples section at the end, when we were selecting interesting examples.  
We thank 
Evgenios Kakariadis for introducing us to Exel's Fell bundle theory.  
This project was partially supported by NSF grant DMS-2154903.   Most of the work on this paper and the sequel \cite{GifII} was completed in 2024, and we thank Mehrdad and Caleb McClure for several discussions around that time. 
AI was only used in the latest drafts, in the couple of weeks  before submission,  for literature references, background information on topics such as amenability, some typesetting in limited places,  generating some examples, and simplifying 
 several of our arguments. 
In particular, while specifically asking ChatGPT to only check for typos in a stretch of text in an advanced draft, it  suggested  what is now Theorem \ref{thm:standardunique}, which in turn led to simplifications of three or four  
other  results, including small improvements of the 
statements of a couple of these.   We carefully checked and modified all such contributions, and  take  full responsibility for the  integrity and accuracy of all citations.  In a forthcoming work we discuss the case that $G$ is compact.  In particular we remark that if $H$ is an open central subgroup of compact $G$ then $G/H$ is finite and most of the techniques in the present paper carry over with few changes.
Indeed in this case every left coset $gH$ is open, and these cosets cover $G$, so finitely many cover $G$ by compactness. Since distinct cosets are disjoint, these are all the cosets. Hence $m=[G:H]<\infty.$  In particular the important 
formula $V_g^* I(F) V_k = \rho(F(g k^{-1}))$ still holds, which is so important for much of our paper.  In his 2027 thesis Alam studies the $G$-ification of  finite-index pairs.

\end{document}